\documentclass[11pt]{amsart}
\usepackage[margin=1.15in]{geometry}
\usepackage{amsmath,amssymb,amsthm,mathrsfs}
\usepackage{enumitem}
\usepackage{booktabs}
\usepackage{longtable}
\usepackage{xcolor}
\usepackage[colorlinks=true,linkcolor=blue!60!black,citecolor=green!40!black,urlcolor=blue!60!black]{hyperref}
\usepackage{tikz-cd}

\newtheorem{theorem}{Theorem}[section]
\newtheorem{proposition}[theorem]{Proposition}
\newtheorem{lemma}[theorem]{Lemma}
\newtheorem{corollary}[theorem]{Corollary}
\newtheorem{thmx}{Theorem}

\theoremstyle{definition}
\newtheorem{definition}[theorem]{Definition}
\newtheorem{remark}[theorem]{Remark}
\newtheorem{example}[theorem]{Example}
\newtheorem{procedure}[theorem]{Procedure}
\newtheorem{test}[theorem]{Test}

\numberwithin{equation}{section}

\newcommand{\Q}{\mathbb{Q}}
\newcommand{\Z}{\mathbb{Z}}
\newcommand{\F}{\mathbb{F}}
\newcommand{\OO}{\mathcal{O}}
\newcommand{\Qbar}{\overline{\mathbb{Q}}}
\newcommand{\Fbar}{\overline{\mathbb{F}}}
\newcommand{\Gal}{\operatorname{Gal}}
\newcommand{\GL}{\operatorname{GL}}
\newcommand{\PGL}{\operatorname{PGL}}
\newcommand{\PSL}{\operatorname{PSL}}
\newcommand{\SL}{\operatorname{SL}}
\newcommand{\Ind}{\operatorname{Ind}}
\newcommand{\Tr}{\operatorname{Tr}}
\newcommand{\Nm}{\operatorname{N}}
\newcommand{\Frob}{\operatorname{Frob}}
\newcommand{\Cl}{\operatorname{Cl}}
\newcommand{\rhobar}{\overline{\rho}}
\newcommand{\Pp}{\mathbb{P}}
\newcommand{\p}{\mathfrak{p}}
\newcommand{\q}{\mathfrak{q}}
\newcommand{\n}{\mathfrak{n}}
\newcommand{\m}{\mathfrak{m}}
\newcommand{\Lp}{\mathfrak{L}}
\newcommand{\cp}[1]{\overline{\mathfrak{p}}_{#1}}  

\newcommand{\new}{\mathrm{new}}
\newcommand{\Fs}{F^{\star}}

\title[Nonsolvable base change over five real quadratic fields]{Langlands base change for Hilbert modular forms\\ over five real quadratic fields}
\author{Luis Dieulefait}
\address{Departament de Matem\`atiques i Inform\`atica, Universitat de Barcelona, Spain, and Centre de Recerca Matem\`atica}
\author{Javier Guill\'an-Rial}
\address{Centre de Recerca Matem\`atica and Universitat de Barcelona, Spain}
\date{\today}

\begin{document}

\begin{abstract}
Let $(F,p)$ be one of the pairs $(\Q(\sqrt2),31)$, $(\Q(\sqrt5),11)$, $(\Q(\sqrt{13}),3)$, $(\Q(\sqrt{37}),3)$, $(\Q(\sqrt{61}),3)$, and let $F'/F$ be a totally real finite Galois extension in which $p$ splits completely. We prove that every Hilbert modular newform over $F$ of odd level and trivial nebentypus admits a base change to $F'$. No solvability assumption is imposed on $F'/F$. The proof follows the strategy of safe chains of congruences introduced by Dieulefait for classical modular forms. We first adapt the Rayuela strategy of Dieulefait and Pacetti to connect an arbitrary newform, through a safe chain, to a newform of weight~$2$ with a supercuspidal prime in the level; along the way we remove the auxiliary assumption used by these authors. We then combine several recent modularity lifting theorems with an explicit computational study, carried out in \textsc{Magma}, of the graphs of safe level-raising congruences in certain spaces of Hilbert newforms of weight~$2$ over each of the five fields. In a note added at the end, we explain how two very recent modularity lifting theorems, which do not require $p$ to be split in the base field, allow one to drop the splitting condition on~$p$: for $\Q(\sqrt2)$, $\Q(\sqrt5)$, $\Q(\sqrt{13})$ and $\Q(\sqrt{61})$, and for $\Q(\sqrt{37})$ outside two small residual images in characteristic~$3$.
\end{abstract}

\maketitle
\tableofcontents
\section{Introduction}\label{sec:intro}

\subsection{The main result}
Let $F$ be a totally real number field, $f$ a Hilbert modular newform over $F$ and $F'/F$ a finite Galois extension of totally real fields. We say that $f$ \emph{satisfies base change to $F'$} if there is a Hilbert modular newform $f'$ over $F'$ whose attached $\lambda$-adic Galois representations are isomorphic to the restrictions to $G_{F'}$ of those attached to~$f$; equivalently, if for one (hence every) prime $\lambda$ of the coefficient field of $f$ the restriction $\rho_{f,\lambda}|_{G_{F'}}$ is modular. The main result of this paper is the following.

\begin{theorem}\label{thm:main}
Let $(F,p)$ be one of the pairs
\[
(\Q(\sqrt2),31),\quad (\Q(\sqrt5),11),\quad (\Q(\sqrt{13}),3),\quad (\Q(\sqrt{37}),3),\quad (\Q(\sqrt{61}),3),
\]
and let $F'/F$ be a totally real finite Galois extension in which the rational prime $p$ splits completely. Then every Hilbert modular newform $f$ over $F$ with trivial nebentypus and odd level $\n$ (that is, $2\nmid \Nm(\n)$) satisfies base change to $F'$.
\end{theorem}

No condition is imposed on $F'/F$ other than the splitting of $p$; in particular $\Gal(F'/F)$ may be nonsolvable. Theorem~\ref{thm:main} is the combination of Theorems~\ref{thm:Q2}, \ref{thm:Q37}, \ref{thm:Q61}, \ref{thm:Q13} and~\ref{thm:Q5} below. In Section~\ref{sec:addendum} we explain how the splitting hypothesis can be removed using modularity lifting theorems that became available while this paper was being completed~\cite{Die-facet,DF-ALT}: this gives base change to every totally real finite Galois extension for $\Q(\sqrt2)$, $\Q(\sqrt5)$, $\Q(\sqrt{13})$ and $\Q(\sqrt{61})$ (Theorem~\ref{thm:nosplit}), and for $\Q(\sqrt{37})$ outside the residual images $\PSL_2(\F_3)$ and $\PGL_2(\F_3)$ in one step (Remark~\ref{rem:p3}).

\subsection{Background}
For $\GL_2$ and solvable extensions, base change is due to Langlands~\cite{Lan80}, after the work of Doi--Naganuma~\cite{DN70,Nag73} and Saito--Shintani~\cite{Sai75,Sai79,Shi79}; Arthur and Clozel~\cite{AC89} extended it to $\GL_n$. These results rely on the trace formula, which gives no information for nonsolvable extensions. The first nonsolvable results came from the Galois side: Hida and Maeda~\cite{HM97} used congruences and the modularity lifting theorems then available to obtain base change for certain level-one classical forms. With the much stronger modularity lifting theorems of the 2000s and the proof of Serre's conjecture by Khare and Wintenberger~\cite{KW09a,KW09b}, Dieulefait proved base change for classical newforms of odd level to totally real Galois fields in which $2,3,7,11$ split~\cite{Die12}, and later to arbitrary totally real fields~\cite{Die15}. The key idea is to use \emph{chains} of congruences that transfer modularity of the restrictions (``safe chains''). This approach was systematised by Dieulefait and Pacetti in~\cite{DP15} (the ``Rayuela'' conjecture), which predicts that any two Hilbert newforms can be linked by a safe chain.

Over totally real fields other than $\Q$ two difficulties appear. First, several of the modularity lifting theorems that make the classical argument work impose conditions on how the residual characteristic behaves in the base field; second, there is no analogue of the explicit knowledge of small-level spaces of classical forms, which in~\cite{Die12,Die15} provides the last links of the chain. Relevant partial results include the modularity and base change of elliptic curves over real quadratic fields~\cite{FHS15,DF15} and the modularity of residual representations with values in small fields~\cite{AKT21}.

\subsection{Strategy}
We fix $F$ and $F'$ as in Theorem~\ref{thm:main}. A congruence $\rho\equiv\rho'$ between $p$-adic Galois representations of $G_F$ is \emph{$F'$-safe} (Definition~\ref{def:safe}) if modularity of $\rho$ implies that of $\rho'$, and modularity of $\rho'|_{G_{F'}}$ implies that of $\rho|_{G_{F'}}$. Changing the prime in a compatible system, safe congruences can be concatenated into safe chains. The proof consists of linking an arbitrary newform $f$ to a newform for which base change is known.

\begin{enumerate}[label=(\arabic*)]
\item \emph{First half (Section~\ref{sec:rayuela}).} Following~\cite{DP15,Die12}, we show that every newform over an arbitrary totally real field, with odd level, even weights and trivial nebentypus, is $F'$-safely connected either to a CM form or to a weight-$2$ newform of level $\q^2\ell_\infty\q_\infty^2$, where $\q_\infty$ is a \emph{good dihedral prime} (Theorem~\ref{thm:rayuela}, Corollary~\ref{cor:rayuela}). As a byproduct, we obtain a version of~\cite[Theorem~2.2]{DP15} without the ``Assumption~1'' made there (Theorem~\ref{thm:DPrefined}).
\item \emph{Second half (Section~\ref{sec:proof}).} For each of the five fields, we introduce in the level a supercuspidal prime $\q$ of small norm (a ``micro good dihedral prime'' in the terminology of~\cite{Die12}), kill all the remaining ramification, including the good dihedral prime, and finally move to weight~$2$ with Steinberg ramification at most at the two primes above a fixed small split prime~$p$. This is where the hypothesis on~$p$ is used.
\item \emph{Last links (Section~\ref{sec:examples}).} The newforms reached in this way lie in four explicit spaces $S_2(\q^2)^\new$, $S_2(\q^2\p)^\new$, $S_2(\q^2\bar\p)^\new$, $S_2(\q^2\p\bar\p)^\new$. We compute them in \textsc{Magma}~\cite{BCP97}, isolate the Galois orbits that can have the relevant supercuspidal type at~$\q$, build the graph of safe level-raising congruences among them and prove base change for one representative of each connected component, using~\cite{DF15} or~\cite{AKT21}.
\end{enumerate}

\subsection{On the hypotheses}
The restriction to odd level comes from the absence of $2$-adic modularity lifting theorems suited to our chains (Remark~\ref{rem:2adic}). Trivial nebentypus forces the weights to be even: the five fields have narrow class number one and a unit of norm $-1$ (Remark~\ref{rem:evenweights}), and the evenness of the weights is used in Section~\ref{sec:rayuela}. The splitting of $p$ in $F'$ is required by the Kisin-type modularity lifting theorem (Theorem~\ref{thm:MLT-split}), which is the only one at our disposal that applies to representations of uncontrolled weight that are not potentially diagonalizable; it is also used to control the residual images of the restrictions to $G_{F'}$. Finally, the choice of the five fields is dictated by the computations: we need two split odd primes of small norm in $F$ and spaces of Hilbert newforms of weight~$2$ that \textsc{Magma} can decompose in reasonable time.

\subsection{Organization}
Section~\ref{sec:tools} fixes conventions and collects the modularity lifting theorems and the results on residual images that are used throughout. Section~\ref{sec:examples} contains the computational part. Section~\ref{sec:rayuela} carries out the first half of the chains and Section~\ref{sec:proof} the second half, field by field. Section~\ref{sec:addendum} is a note added at the last minute on the removal of the splitting hypothesis. Appendix~\ref{app:orbits} records intrinsic characterizations of the Galois orbits used in Section~\ref{sec:examples}; the code and the full output of the computations are available at \url{https://github.com/jgrmath/GL2-BaseChange}.

\subsection{Relation with the second author's thesis}
The content of this paper is the PhD thesis of the second author~\cite{GR26}, written under the supervision of the first author and deposited at the Universitat de Barcelona in September 2026. Except for the addition of the two references~\cite{Die-facet,DF-ALT} on new modularity lifting theorems, which give the improved result without the splitting hypothesis (Section~\ref{sec:addendum}), and a few minor corrections, the mathematical content of this paper coincides with that of the thesis; here it is presented in summarized form and without the preliminary material.

\subsection*{Acknowledgements}
The second author thanks Nuno Freitas for his help and Tadashi Ochiai for his hospitality during a research stay in Tokyo. The second author's work is supported by the Spanish State Research Agency through the Severo Ochoa and Mar\'ia de Maeztu Program for Centers and Units of Excellence in R\&D (CEX2020-001084-M), with the project PRE2021-100072, and by the projects PID2022-136944NB-I00 and PID2019-107297GB-I00; and by the Ag\`encia de Gesti\'o d'Ajuts Universitaris i de Recerca, 2021 SGR 01468. We thank the CERCA Programme/Generalitat de Catalunya for institutional support.
\section{Conventions and tools}\label{sec:tools}

\subsection{Conventions}
Throughout, $F$ denotes a totally real number field. Primes of $F$ are denoted by fraktur letters and rational primes by roman letters. If $F'/F$ is a finite extension and $\mathfrak{L}$ is a prime of $F'$ above $\mathfrak{l}$, we say that $\mathfrak{L}$ is \emph{split} over $F$ if $e(\mathfrak{L}\mid\mathfrak{l})=f(\mathfrak{L}\mid\mathfrak{l})=1$, and that $\mathfrak{l}$ is split in $F'$ if all primes above it are. For an odd prime $p$ we write $\Fs$ for the unique quadratic subextension of $F(\zeta_p)/F$, that is, $\Fs=F(\sqrt{p^\ast})$ with $p^\ast=(-1)^{(p-1)/2}p$. We write $\Pp\rho$ for the projectivization of a representation $\rho$, $\chi_p$ for the $p$-adic cyclotomic character, $\bar\chi_p$ for its reduction and $\omega_p$ for the Teichm\"uller lift of $\bar\chi_p$. Two extensions $E/F$ and $F'/F$ are called \emph{disjoint} if $E\cap F'=F$; we only use this when one of them is Galois.

We normalize Hilbert modular forms as in~\cite{Dim05} (the ``arithmetic'' normalization, which coincides with the one used by \textsc{Magma} in parallel weight $2$). For a newform $f$ we write $K_f$ for its coefficient field, $[f]$ for its Galois orbit, and, for an embedding $\iota\colon K_f\hookrightarrow\Qbar_\ell$, $\rho_{f,\iota}\colon G_F\to\GL_2(\Qbar_\ell)$ for the attached Galois representation~\cite{Tay89,Jar97}, normalized so that $\det\rho_{f,\iota}=\psi\chi_\ell^{k_0-1}$, where $k_0$ is the largest weight and $\psi$ the nebentypus, viewed as a finite order character of $G_F$. We write $\rhobar_{f,\iota}$ for its semisimplified reduction. Local properties of $\rho_{f,\iota}$ (the Weil--Deligne type at primes not above $\ell$ and the Hodge--Tate weights) do not depend on $\iota$, and we attribute them to $f$. When $\ell$ splits as $\ell\OO_F=\p\bar\p$ in a real quadratic field and $f$ has weights $(k_1,k_2)$ with $k_1\ge k_2$, the Hodge--Tate weights of $\rho_{f,\iota}$ are $\{0,k_1-1\}$ and $\{\tfrac{k_1-k_2}{2},\tfrac{k_1+k_2}{2}-1\}$.

\begin{definition}
A newform $f$ is \emph{Steinberg at most} at a prime $\mathfrak{l}$ if its inertial type at $\mathfrak{l}$ is $(1\oplus1,N)$ for some monodromy operator $N$ (so $f$ is either unramified or an unramified twist of Steinberg at $\mathfrak{l}$).
\end{definition}

By abuse of language, we say that a newform $f$ has level $\n$ if its exact level divides $\n$; thus a newform that is Steinberg at most at $\mathfrak{l}$ is said to have level divisible by $\mathfrak{l}$ even if it is unramified there. Since we only use the Galois representations, this causes no ambiguity. Two newforms $f,g$ are \emph{congruent modulo $\ell$} if there are embeddings $\iota,\iota'$ into $\Qbar_\ell$ with $\rhobar_{f,\iota}\simeq\rhobar_{g,\iota'}$; equivalently, their Hecke eigenvalues are congruent modulo a prime above $\ell$ for all but finitely many primes.

\begin{remark}\label{rem:evenweights}
If $F$ has odd degree, or even degree and a unit of norm $-1$, then a newform over $F$ with trivial nebentypus has even weights~\cite[Prop.~1.1.17]{GR26}: the finite part of the central character evaluated at the finite idele $(-1)^\infty$ (respectively $\varepsilon^\infty$ for a unit $\varepsilon$ of norm $-1$) equals $(-1)^{k_0}$. All five fields in Theorem~\ref{thm:main} have a fundamental unit of norm $-1$. For fields such as $\Q(\sqrt3)$ this argument breaks down, and so does the method of this paper.
\end{remark}

\begin{remark}\label{rem:2adic}
We never use $2$-adic or mod $2$ representations: the modularity lifting theorems available in residual characteristic $2$ do not fit our chains. This is why the level is assumed to be odd.
\end{remark}

\subsection{Safe congruences and safe chains}

\begin{definition}\label{def:safe}
Let $F'/F$ be a finite Galois extension of totally real fields and $\rho,\rho'\colon G_F\to\GL_2(\Qbar_p)$ two $p$-adic Galois representations. We say that $\rho$ is \emph{$F'$-safely congruent} to $\rho'$, and write $\rho\rightsquigarrow\rho'$, if:
\begin{enumerate}[label=(\roman*)]
\item $\rhobar\simeq\rhobar'$;
\item if $\rho$ is modular, then so is $\rho'$;
\item if $\rho'|_{G_{F'}}$ is modular, then so is $\rho|_{G_{F'}}$.
\end{enumerate}
We say that $\rho$ is safely congruent to $\rho'$ \emph{up to twist} if it is safely congruent to a twist of $\rho'$ by a finite order character.
\end{definition}

The relation is not symmetric. In practice, (ii) holds because $\rho'$ is constructed as a modular lift, and (iii) is a modularity lifting theorem applied to $\rho|_{G_{F'}}$. If $\rho=\rho_{f,\iota}$ is safely congruent to $\rho'=\rho_{g,\iota'}$ and $g$ satisfies base change to $F'$, then so does~$f$. If $\rho'$ belongs to the compatible system of a newform, we may change the prime and look for a new safe congruence starting from another member of the system; iterating, we obtain an \emph{$F'$-safe chain} $\rho_0\rightsquigarrow\rho_1,\ \rho_1'\rightsquigarrow\rho_2,\dots$, where $\rho_i$ and $\rho_i'$ belong to the same compatible system. If the newform at the end of the chain satisfies base change to $F'$, so does the one at the beginning. Twisting and internal or external conjugation preserve modularity, hence base change.

\begin{remark}\label{rem:solvable}
Let $\widetilde F\subset F'$ be a subfield containing $F$ such that $F'/\widetilde F$ is Galois with solvable group. By solvable base change and descent~\cite{Lan80}, a representation of $G_{\widetilde F}$ is modular if and only if its restriction to $G_{F'}$ is. Hence, to check (iii) it suffices to check that modularity of $\rho'|_{G_{\widetilde F}}$ implies that of $\rho|_{G_{\widetilde F}}$; the field $\widetilde F$ need not be Galois over $F$. We use this with $\widetilde F$ the fixed field of a decomposition group.
\end{remark}

\subsection{Modularity lifting theorems}
Let $p$ be an odd prime. All the representations to which we apply the following results are restrictions of representations attached to Hilbert newforms of weights $\ge2$, hence ramified at finitely many primes and potentially semistable with distinct Hodge--Tate weights at the primes above~$p$.

\begin{thmx}[Kisin-type MLT; {\cite[Thm.~6.3]{HT15}} for $p\ge5$, {\cite[Thm.~4.7]{Tun21}} for $p=3$]\label{thm:MLT-split}
Let $F$ be a totally real field in which $p$ splits completely and let $\rho\colon G_F\to\GL_2(\Qbar_p)$ be continuous, ramified at finitely many primes, and potentially semistable with distinct Hodge--Tate weights at each $v\mid p$. If $\rhobar$ is modular and $\rhobar|_{G_{F(\zeta_p)}}$ is absolutely irreducible, then $\rho$ is modular up to twist.
\end{thmx}

Apart from the very recent results discussed in Section~\ref{sec:addendum}, this is the only theorem available to us that applies to representations of arbitrary, uncontrolled weight that are not known to be potentially diagonalizable. It is the reason for the hypothesis on $p$ in Theorem~\ref{thm:main}; see Section~\ref{sec:addendum}.

\begin{thmx}[{\cite[Thm.~3.2.2]{BD14}}, weight $2$]\label{thm:BD}
Let $\rhobar\colon G_F\to\GL_2(\Fbar_p)$ be modular with $\rhobar|_{G_{F(\zeta_p)}}$ irreducible; if $p=5$, assume moreover that the projective image of $\rhobar(G_{F(\zeta_5)})$ is not $\PSL_2(\F_5)$. Let $\psi$ be a character lifting $\det\rhobar$ with $\psi\chi_p^{-1}$ of finite order, and let $S$ be a finite set of places containing those above $p$ and those where $\rhobar$ or $\psi$ ramify. Suppose that for each $v\in S$ we are given a lift $\rho_v$ of $\rhobar|_{G_{F_v}}$ with $\det\rho_v|_{I_v}=\psi|_{I_v}$, which is potentially Barsotti--Tate if $v\mid p$ (with the usual compatibility on potentially ordinary places). Then $\rhobar$ has a modular lift $\rho$ of parallel weight $2$, unramified outside $S$, with $\det\rho=\psi$ and with the Weil--Deligne type of $\rho_v$ at each $v\in S$. Moreover, as shown in the proof (see~\cite[\S2]{FHS15}), every lift of $\rhobar$ with these local properties is modular. If $\det\rhobar=\bar\chi_5$, the extra condition for $p=5$ can be dropped~\cite{FHS15}.
\end{thmx}

In particular, Theorem~\ref{thm:BD} is a modularity lifting theorem for weight-$2$ representations (take as local lifts the restrictions of the given representation) without any assumption on the splitting of $p$ in~$F$.

\begin{thmx}[{\cite[Thm.~4.2.1]{BLGGT14}}]\label{thm:BLGGT}
Let $p\ge7$ and let $\rho\colon G_F\to\GL_2(\Qbar_p)$ be irreducible, ramified at finitely many primes, de Rham with distinct Hodge--Tate weights and potentially diagonalizable at all $v\mid p$. If $\rhobar|_{G_{F(\zeta_p)}}$ is absolutely irreducible and $\rhobar$ is ordinarily automorphic or potentially diagonalizably automorphic, then $\rho$ is modular.
\end{thmx}

By~\cite[Lemma~1.4.3]{BLGGT14} and~\cite[Lemma~4.4.1]{GK14}, $\rho|_{G_{F_v}}$ is potentially diagonalizable if $p$ is unramified in $F$ and $\rho|_{G_{F_v}}$ is crystalline with Hodge--Tate weights in the Fontaine--Laffaille range (for representations attached to newforms: weights in $\{2,\dots,p-1\}$), or crystalline and ordinary; or if $\rho|_{G_{F_v}}$ is potentially Barsotti--Tate. Potential diagonalizability is preserved under restriction to $G_{F'}$ for any finite extension $F'/F$. We also use the version of~\cite[Thm.~4.4.1]{BLGGT14} with prescribed local lifts, extended from CM to totally real fields by solvable base change~\cite[proof of Thm.~3.3]{DP15}.

We use the following results on the existence of lifts.
\begin{itemize}
\item \emph{Crystalline lifts}~\cite[Thm.~1.1, Thm.~4.5]{DR18}: if $\rhobar$ is modular and irreducible (with the usual conditions), it has a modular lift that is crystalline at all $v\mid p$, of some parallel weight; if no prime above $p$ divides the level, the weight can be prescribed (we use weights $4$ and $6$ for $p=3$).
\item \emph{Weight-$2$ local lifts in the Fontaine--Laffaille range}~\cite[\S3.2.2(i)]{KW09b}, \cite[Thm.~6.22]{Sav05}: if $\ell$ splits completely in $F$, $v\mid\ell$, and $\rho|_{G_{F_v}}$ is crystalline with Hodge--Tate weights $\{0,k-1\}$, $2\le k\le \ell-1$, then $\rhobar|_{G_{F_v}}$ has a potentially Barsotti--Tate lift of inertial type $(\omega_\ell^{k-2}\oplus1,0)$.
\item \emph{Supercuspidal lifts}~\cite[proof of Prop.~3.9]{BD26}: for $\ell$ split in $F$ and $v\mid\ell$, the reduction $\rhobar|_{G_{F_v}}$ of a crystalline representation with Hodge--Tate weights in the Fontaine--Laffaille range admits potentially Barsotti--Tate lifts of unramified supercuspidal type, induced from the unramified quadratic extension of $F_v\simeq\Q_\ell$ by a character of order dividing $\ell^2-1$ on inertia, whose order is determined by the weight; the specific types used are described in Section~\ref{sec:proof}.
\item \emph{Minimal lifts}. Let $\mathfrak{l}\nmid p$ and suppose that $f$ is principal series $(\chi_1\oplus\chi_2,0)$ or supercuspidal $\Ind\chi$ at $\mathfrak l$, and that the characters have order divisible by $p$ on inertia. Reducing modulo $p$ and taking Teichm\"uller lifts, $\rhobar_{f,\iota}|_{G_{F_\mathfrak{l}}}$ admits a lift of the same shape with characters of order prime to $p$ on inertia, except that a monodromy operator may appear if the characters become equal (or trivial) modulo $p$. We call these \emph{minimal lifts}. Used with Theorem~\ref{thm:BD}, they allow us to remove the $p$-part of the inertial characters in the level.
\item \emph{Level raising}~\cite[Thm.~5.4.6]{Spe18}, \cite[Thm.~1]{Tay89}: let $f\in S_2(\n)^\new$ have trivial nebentypus, let $\p\nmid\ell\n$ with $\ell\nmid\Nm(\p)+1$, and suppose that $a_\p(f)\equiv\pm(\Nm(\p)+1)\pmod{\Lp}$ for a prime $\Lp\mid\ell$ of $K_f$ with $\rhobar_{f,\Lp}$ irreducible. Then there is $g\in S_2(\n\p)^\new$ congruent to $f$ modulo~$\Lp$.
\end{itemize}

\subsection{Residual images}
Let $p$ be odd and $\rhobar\colon G_F\to\GL_2(\Fbar_p)$ odd. Since $\rhobar$ is odd, it is irreducible if and only if it is absolutely irreducible. By Dickson's theorem, an irreducible $\rhobar$ has projective image that is dihedral, exceptional ($A_4$, $S_4$ or $A_5$) or contains $\PSL_2(\F_{p^r})$ (``big image''); the image is nonsolvable exactly when it is $A_5$ or contains $\PSL_2(\F_{p^r})$ with $p^r\neq3$.

\begin{definition}
An irreducible odd $\rhobar$ is \emph{bad dihedral} if $\rhobar|_{G_{F(\zeta_p)}}$ is reducible.
\end{definition}

\begin{lemma}[{\cite[Lemma~1.13]{DP23}}]\label{lem:TW}
$\rhobar|_{G_{F(\zeta_p)}}$ is irreducible if and only if $\rhobar|_{G_{\Fs}}$ is. If $\rhobar$ is irreducible and bad dihedral, then its projective image is dihedral and $\rhobar\simeq\Ind_{\Fs}^F\varphi$ for a character $\varphi$ of $G_{\Fs}$.
\end{lemma}

\begin{proposition}\label{prop:localInd}
Let $\mathfrak{l}$ be a prime of $F$ of odd residue characteristic $\ell\neq p$ such that $\rhobar|_{G_{F_\mathfrak{l}}}$ is irreducible, of the form $\Ind_{F_{\mathfrak l^2}}^{F_\mathfrak{l}}\psi$, where $F_{\mathfrak l^2}$ is the unramified quadratic extension of $F_\mathfrak{l}$. Then $\rhobar$ is irreducible; if moreover $\mathfrak{l}$ splits in $\Fs/F$, then $\rhobar$ is not bad dihedral. More generally, if $\widetilde F/F$ is a totally real extension with a prime $\widetilde{\mathfrak l}$ above $\mathfrak l$ split over $F$, then $\rhobar(G_{\widetilde F})\supseteq\rhobar(G_{F_\mathfrak{l}})$, so $\rhobar|_{G_{\widetilde F}}$ is irreducible, and it is not bad dihedral if $\mathfrak{l}$ splits in $\Fs/F$.
\end{proposition}

\begin{proof}
Irreducibility follows since the local image is irreducible. If $\mathfrak l$ splits in $\Fs$, the decomposition group at a prime above $\mathfrak l$ in $G_{\Fs}$ equals $G_{F_\mathfrak l}$, so $\rhobar|_{G_{\Fs}}$ is irreducible. For the last assertion, $\widetilde F_{\widetilde{\mathfrak l}}=F_\mathfrak{l}$; and if $\mathfrak l$ splits in $\Fs=F(\sqrt{p^\ast})$, then $\widetilde{\mathfrak l}$ splits in $\widetilde F(\sqrt{p^\ast})=\widetilde F^\star$, so the same argument applies over $\widetilde F$.
\end{proof}

\begin{corollary}\label{cor:sc-notbad}
Let $f$ be a newform over $F$ that is unramified supercuspidal at a prime $\mathfrak l$ of odd residue characteristic $\ell\neq p$, induced from a character whose restriction to inertia has order $n$ prime to $p\ell$. Then for every $\iota\colon K_f\hookrightarrow\Qbar_p$ the representation $\rhobar_{f,\iota}$ is irreducible, and it is not bad dihedral if $\mathfrak l$ splits in $\Fs/F$. The same holds for $\rhobar_{f,\iota}|_{G_{\widetilde F}}$ for any $\widetilde F$ as in Proposition~\ref{prop:localInd}.
\end{corollary}

\begin{proof}
The reduction of $\rho_{f,\iota}|_{G_{F_\mathfrak l}}$ is still induced from a character of order $n$ on inertia (cf.~\cite[Lemma~6.3]{KW09a}), and we apply Proposition~\ref{prop:localInd}.
\end{proof}

\begin{proposition}[{\cite[Lemma~3.2]{Die12}}]\label{prop:nonsolvable}
If $\rhobar$ has nonsolvable image and $F'/F$ is a totally real extension, then $\rhobar|_{G_{F'}}$ has nonsolvable image.
\end{proposition}

\begin{proof}
For $F'/F$ Galois, the projective image of $G_{F'}$ is a normal subgroup of the projective image of $G_F$ containing the image of a complex conjugation, which is nontrivial; the only nontrivial normal subgroups of $A_5$, $\PSL_2(\F_{p^r})$ and $\PGL_2(\F_{p^r})$ ($p^r\ne3$) are nonsolvable. The general case follows by passing to the Galois closure.
\end{proof}

\begin{proposition}\label{prop:disjoint}
Let $E/F$ be the extension cut out by $\rhobar$ (or by its projectivization) and $F'/F$ a finite extension with $E\cap F'=F$. Then $\rhobar(G_{F'})=\rhobar(G_F)$ (respectively, the same holds for the projective images). If $\rhobar\simeq\Ind_K^F\varphi$ with $K\cap F'=F$, then $\rhobar|_{G_{F'}}\simeq\Ind_{KF'}^{F'}(\varphi|_{G_{KF'}})$; if $K\subseteq F'$, the restriction is reducible.
\end{proposition}

\begin{proposition}\label{prop:order}
Let $\ell\neq p$ be odd and suppose $\rhobar|_{G_{F_\mathfrak l}}\simeq\Ind\psi$ is irreducible with $\psi|_{I}$ of order $t^r$, $t$ prime. Then the projective image of $\rhobar$ contains an element of order $t^k$ with $1\le k\le r$. More precisely, if $\psi|_I$ has eigenvalues $\xi,\xi^{\Nm\mathfrak l}$ on inertia, the projective image contains an element of order equal to the order of $\xi^{1-\Nm\mathfrak l}$.
\end{proposition}

\begin{proposition}\label{prop:dihedral-restriction}
Let $\rhobar\simeq\Ind_K^F\varphi$ be odd and dihedral with $K\neq\Fs$. Suppose that there is a prime $\mathfrak l$ of odd residue characteristic $\ell\ne p$ such that $\rhobar|_{G_{F_\mathfrak l}}\simeq\Ind_{F_{\mathfrak l^2}}^{F_\mathfrak l}\psi$ is irreducible, with $\psi|_{I_\mathfrak l}$ of order $n\ge4$. Then $\rhobar$ is not bad dihedral. If moreover $F'/F$ is a totally real extension disjoint from $K$ with a prime above $\mathfrak l$ split over $F$, then $\rhobar|_{G_{F'}}$ is dihedral and not bad dihedral.
\end{proposition}

\begin{proof}
If $\mathfrak l$ splits in $\Fs$, apply Proposition~\ref{prop:localInd}. Otherwise $\mathfrak l$ is inert in $\Fs$, and there is $x\in I_\mathfrak l\subset G_{\Fs}$ with $\rhobar(x)=\mathrm{diag}(\xi,\xi')$, $\xi\ne\xi'$. Choosing $\sigma\in G_{\Fs}\setminus G_K$, the matrix $\rhobar(\sigma)$ is antidiagonal in the basis adapted to $\Ind_K^F\varphi$; a matrix conjugating both $\rhobar(x)$ and $\rhobar(\sigma)$ into a Borel subgroup cannot exist, so $\rhobar|_{G_{\Fs}}$ is irreducible. The statement over $F'$ follows from Proposition~\ref{prop:disjoint} and the same argument, since the decomposition group at the split prime of $F'$ maps onto $\rhobar(G_{F_\mathfrak l})$. See~\cite[Prop.~1.3.60]{GR26} for details.
\end{proof}

\begin{corollary}\label{cor:dihedral-safe}
Let $F'/F$ be a finite Galois extension of totally real fields and $f$ a newform over $F$ which is unramified supercuspidal at a prime $\mathfrak l$ of odd residue characteristic $\ell\ne p$, induced from a character of order $n\ge4$ on inertia, $n$ prime to $\ell p$. Assume that $f$ has weight $2$ or that $p$ splits in $F'$. If $\rhobar_{f,\iota}\simeq\Ind_K^F\varphi$ is dihedral with $K\neq\Fs$ and $K$ disjoint from $F'$, and $\rhobar_{f,\iota}$ has a lift $\rho'$ such that $\rho'|_{G_{F'}}$ is modular, then $\rho_{f,\iota}|_{G_{F'}}$ is modular.
\end{corollary}

\begin{proof}
Let $\widetilde F$ be the fixed field in $F'$ of the decomposition group of a prime $\mathfrak L\mid\mathfrak l$. Then $F'/\widetilde F$ is solvable, $\widetilde F$ is disjoint from $K$, the prime of $\widetilde F$ below $\mathfrak L$ is split over $F$, and $p$ splits in $\widetilde F$ if it splits in $F'$. By Remark~\ref{rem:solvable} it suffices to work over $\widetilde F$, where $\rhobar|_{G_{\widetilde F}}$ is irreducible and not bad dihedral by Proposition~\ref{prop:dihedral-restriction}, and we conclude by Theorem~\ref{thm:BD} or Theorem~\ref{thm:MLT-split}.
\end{proof}

\begin{remark}\label{rem:CM}
If $f$ has CM by a totally imaginary quadratic extension $E/F$ and a Hecke character $\psi$, then $\rho_{f,\iota}=\Ind_E^F\psi$, and for any totally real $F'$ the restriction is induced from $EF'/F'$; hence CM forms satisfy base change to every totally real finite Galois extension. If a CM form appears in a safe chain, the chain may be stopped there.
\end{remark}
\section{The last links: base change in four explicit spaces}\label{sec:examples}

In this section $F$ is one of the fields $\Q(\sqrt2)$, $\Q(\sqrt5)$, $\Q(\sqrt{13})$, $\Q(\sqrt{37})$, $\Q(\sqrt{61})$, which have narrow class number one. For a rational prime $\ell$ split in $F$ we write $\ell\OO_F=\p_\ell\cp{\ell}$, where the bar denotes the action of the nontrivial element of $\Gal(F/\Q)$; the choice of $\p_\ell$ is fixed by a generator below. We fix a fundamental unit $\varepsilon$ and write $\infty_1,\infty_2$ for the real places.

\subsection{Statement}

\begin{table}[ht]
\centering
\begin{tabular}{@{}lllllll@{}}
\toprule
$F$ & $P(X)$, $F=\Q(w)$ & $\varepsilon$ & $\q$ & $t$ & $\p,\bar\p$ & $\p$, $\q$ (generators)\\
\midrule
$\Q(\sqrt{13})$ & $X^2-X-3$ & $w+1$ & $\p_{43}$ & $11$ & $\p_3,\cp3$ & $\p_3=(-w)$, $\p_{43}=(-4w-1)$\\
$\Q(\sqrt{37})$ & $X^2-X-9$ & $2w+5$ & $\p_{7}$ & $4$ & $\p_3,\cp3$ & $\p_3=(-w+3)$, $\p_{7}=(w+1)$\\
$\Q(\sqrt{5})$ & $X^2-X-1$ & $w$ & $\p_{31}$ & $32$ & $\p_{11},\cp{11}$ & $\p_{11}=(-3w+2)$, $\p_{31}=(-5w+2)$\\
$\Q(\sqrt{2})$ & $X^2-2$ & $w+1$ & $\p_{7}$ & $4$ & $\p_{31},\cp{31}$ & $\p_{31}=(4w+1)$, $\p_{7}=(-2w+1)$\\
$\Q(\sqrt{61})$ & $X^2-X-15$ & $5w+17$ & $\p_{13}$ & $7$ & $\p_3,\cp3$ & $\p_3=(-w-3)$, $\p_{13}=(-w-1)$\\
\bottomrule
\end{tabular}
\caption{Data for the five fields. Here $w$ is a fixed root of $P$, $\q$ is the supercuspidal prime, $t$ the order on inertia of the inducing character, and $\p,\bar\p$ the two primes above the auxiliary prime $p$ of Theorem~\ref{thm:main}.}
\label{tab:data}
\end{table}

\begin{theorem}\label{thm:examples}
Let $F$, $\q$, $t$, $\p$, $\bar\p$ be as in one row of Table~\ref{tab:data}. Let $f$ be a Hilbert newform of parallel weight $2$ and trivial nebentypus over $F$ whose level is divisible only by $\q$, $\p$ and $\bar\p$, such that
\begin{itemize}
\item $f$ is unramified supercuspidal at $\q$, induced from a character of order $t$ on inertia; and
\item $f$ is Steinberg at most at $\p$ and at $\bar\p$.
\end{itemize}
Then $f$ satisfies base change to every totally real finite Galois extension $F'/F$.
\end{theorem}

The statement does not depend on the choice of the prime $\q$ above $q$, since internal conjugation by $\Gal(F/\Q)$ preserves base change. Note that $t\mid q+1$ and $t\nmid q-1$ in all cases. By the conductor formulas, $f$ lies in one of
\[
S_2(\q^2)^\new,\quad S_2(\q^2\p)^\new,\quad S_2(\q^2\bar\p)^\new,\quad S_2(\q^2\p\bar\p)^\new.
\]
The proof has three steps. We compute the Galois orbits of these spaces and select the \emph{candidate} orbits, those passing a test (Test~\ref{test:sc}) satisfied by every newform with the prescribed type at $\q$; the result is unconditional, in the sense that we prove base change for all candidate orbits (that forms with the prescribed type actually exist follows from Section~\ref{sec:proof}). We then show that the candidates are connected by safe level-raising congruences. Finally we prove base change for one orbit in each connected component.

\subsection{Tools}

\begin{lemma}\label{lem:rayclass}
Let $\m=\m_0\m_\infty$ be a modulus of a number field $F$ and $\p\nmid\m_0$ a prime of residue characteristic $p$. Then for every $k\ge1$, $|\Cl_{\m_0\p^k\m_\infty}(\OO_F)|=p^M|\Cl_{\m_0\p\m_\infty}(\OO_F)|$ for some $M\ge0$.
\end{lemma}

\begin{proof}
By the exact sequence for ray class groups (e.g.~\cite[Cor.~6.7]{KL25}) the quotient
\[
|\Cl_{\m_0\p^k\m_\infty}(\OO_F)|\,/\,|\Cl_{\m_0\p\m_\infty}(\OO_F)|
\]
divides $|(1+\p)/(1+\p^k)|$, which is a power of $p$.
\end{proof}

Hence, for an odd prime $\p$, the $2$-part of $\Cl_{\p^\infty\infty_1\infty_2}(\OO_F)$ equals that of $\Cl_{\p\infty_1\infty_2}(\OO_F)$, which \textsc{Magma} computes. A quadratic character of the inertia group of $\Q_\ell$, $\ell$ odd, is $\omega_\ell^{(\ell-1)/2}$.

\begin{lemma}\label{lem:characters}
For each row of Table~\ref{tab:data} and each $\mathfrak l\in\{\q,\p,\bar\p\}$, there is a unique quadratic character $\psi_{\mathfrak l}\colon G_F\to\{\pm1\}$ unramified at all finite primes other than $\mathfrak l$; its restriction to $I_{\mathfrak l}\simeq I_{\Q_\ell}$ is $\omega_\ell^{(\ell-1)/2}$, and $\psi_{\bar\p}=\psi_{\p}^\sigma$. The corresponding quadratic extensions are given in Table~\ref{tab:characters}. All of them are not totally real, except the one attached to $\p_{13}$ over $\Q(\sqrt{61})$, which is totally real.
\end{lemma}

\begin{proof}
In each case the $2$-part of $\Cl_{\mathfrak l\infty_1\infty_2}(\OO_F)$ is cyclic (isomorphic to $\Z/2$, except for $\mathfrak l=\p_{13}$ over $\Q(\sqrt{61})$, where it is $\Z/4$), so by Lemma~\ref{lem:rayclass} there is a unique quadratic extension ramified only at $\mathfrak l$ among the finite primes. The extensions are computed explicitly; the claim on inertia follows from the uniqueness of quadratic characters of $I_{\Q_\ell}$, and the statement on $\bar\p$ from conjugation.
\end{proof}

\begin{table}[ht]
\centering
\begin{tabular}{@{}llll@{}}
\toprule
$F$ & $\mathfrak l$ & quadratic extension & minimal polynomial over $\Q$\\
\midrule
$\Q(\sqrt{13})$ & $\p_{43}$ & $F(\sqrt{4w+1})$ & $X^4-6X^2-43$\\
 & $\p_3$ & $F(\sqrt{-w})$ & $X^4+X^2-3$\\
$\Q(\sqrt{37})$ & $\p_7$ & $F(\sqrt{w+1})$ & $X^4-3X^2-7$\\
 & $\p_3$ & $F(\sqrt{w-3})$ & $X^4+5X^2-3$\\
$\Q(\sqrt{5})$ & $\p_{31}$ & $F(\sqrt{-5w+2})$ & $X^4+X^2-31$\\
 & $\p_{11}$ & $F(\sqrt{3w-2})$ & $X^4+X^2-11$\\
$\Q(\sqrt{2})$ & $\p_{7}$ & $F(\sqrt{2w-1})$ & $X^4+2X^2-7$\\
 & $\p_{31}$ & $F(\sqrt{4w+1})$ & $X^4-2X^2-31$\\
$\Q(\sqrt{61})$ & $\p_{13}$ & $F(\sqrt{\varepsilon(w+1)})$ & $X^4-211X^2+13$\\
 & $\p_{3}$ & $F(\sqrt{w+3})$ & $X^4-7X^2-3$\\
\bottomrule
\end{tabular}
\caption{The quadratic extensions attached to the characters $\psi_{\mathfrak l}$.}
\label{tab:characters}
\end{table}

\begin{proposition}[{\cite[Cor.~3.3]{Pac13}}]\label{prop:pacetti}
Let $f$ be a newform of level $\q^2\n$, $\q\nmid\n$, with trivial nebentypus, where $\q$ lies above a prime $q$ split in $F$. Then the type of $f$ at $\q$ is Steinberg if $f\otimes\psi_\q$ has level $\q\n$; principal series if it is not Steinberg and the Atkin--Lehner eigenvalues satisfy $W_\q(f)=\left(\frac{-1}{q}\right)W_\q(f\otimes\psi_\q)$; and supercuspidal otherwise.
\end{proposition}

The statement in~\cite{Pac13} is for classical forms, but it is purely local and $F_\q\simeq\Q_q$. If $f$ is supercuspidal at $\q$, then $f\otimes\psi_\q$ has the same level as $f$; it may lie in the same Galois orbit (an \emph{inner twist}).

\begin{lemma}[{\cite[Lemma~3.2]{DPT21}}]\label{lem:DPT}
If $f$ has trivial nebentypus and is supercuspidal at $\q$, with $q$ split in $F$, induced from a character of order $t$, then $\Q(\zeta_t)^+\subseteq K_f$.
\end{lemma}

\begin{test}[Supercuspidality test]\label{test:sc}
Let $[f]$ be a Galois orbit in $S_2(\q^2\n)^\new$ with $\n\mid\p\bar\p$.
\begin{enumerate}[label=(\arabic*)]
\item (\textsc{Twist}) Identify $f\otimes\psi_\q$ by comparing a few Hecke eigenvalues with the newforms in $S_2(\q^2\n)^\new$, $S_2(\q\n)^\new$ and $S_2(\n)^\new$, and keep $[f]$ only if $f\otimes\psi_\q\in S_2(\q^2\n)^\new$.
\item ($W_\q$) Keep $[f]$ only if $W_\q(f)\ne\left(\frac{-1}{q}\right)W_\q(f\otimes\psi_\q)$.
\item ($\Q(\zeta_t)^+$) Keep $[f]$ only if $\Q(\zeta_t)^+\subseteq K_f$ (relevant only for $t\in\{7,11,32\}$).
\end{enumerate}
\end{test}

\begin{lemma}[Irreducibility test]\label{lem:irred}
Let $f$ have weight $2$, trivial nebentypus and level $\n$, let $\Lp\mid\ell$ be a prime of $K_f$, $\ell$ odd, with residue field $k$. If for some prime $\mathfrak r\nmid\ell\n$ the polynomial $X^2-a_{\mathfrak r}(f)X+\Nm(\mathfrak r)\in k[X]$ is irreducible, then $\rhobar_{f,\Lp}$ is irreducible.
\end{lemma}

\begin{proof}
If $\rhobar_{f,\Lp}$ were reducible over $k$, it would have semisimplification $\psi\bar\chi_\ell\oplus\psi^{-1}$ with $\psi$ valued in $k^\times$, and all characteristic polynomials of Frobenius elements would split over~$k$.
\end{proof}

\begin{test}[Dihedral test]\label{test:dihedral}
Let $f$ be as above, of level $\q^2\n$, $\n\mid\p\bar\p$, and $\Lp\mid\ell$ with $\ell\ge7$ unramified in $F$ and $\rhobar_{f,\Lp}$ irreducible. By~\cite[Prop.~2]{DD06} (based on~\cite{Dim05}), either $\rhobar_{f,\Lp}$ has big image or $\rhobar_{f,\Lp}\simeq\Ind_E^F\alpha$ with $E/F$ quadratic and ramified only at primes dividing the level. As $F$ has class number one, $E$ belongs to the explicit finite set of fields $F(\sqrt{\pm\varepsilon^a w_1^{b_1}w_2^{b_2}w_3^{b_3}})$, where $w_i$ generate $\q,\p,\bar\p$. For each such $E$, find a prime $\mathfrak r\nmid\ell\q\n$ inert in $E$ with $a_{\mathfrak r}(f)\not\equiv0\pmod\Lp$; if this succeeds for all $E$, then $\rhobar_{f,\Lp}$ has big image.
\end{test}

These tests depend only on the orbit and on the reduction of Hecke eigenvalues, not on the chosen embedding.

\begin{procedure}[Safe level-raising graph]\label{proc:graph}
Let $X$ be the set of candidate orbits. For $[f]\in X$ of level $\q^2\n$ with $\n\in\{\OO_F,\p,\bar\p\}$, say $\p\nmid\n$:
\begin{enumerate}[label=(\arabic*)]
\item compute $a_\p(f)$ for one representative and factor $(a_\p(f)^2-(\Nm\p+1)^2)\OO_f$; keep the primes $\Lp$ not dividing the level, of residue characteristic $\ell\ge7$ with $\ell\nmid d_F(\Nm\p+1)$;
\item for such $\Lp$, apply Lemma~\ref{lem:irred}; if $\rhobar_{f,\Lp}$ is irreducible there is $g\in S_2(\q^2\n\p)^\new$ congruent to $f$ modulo $\Lp$;
\item identify $[g]$ by comparing, for a few primes $\mathfrak r$, the characteristic polynomial of $a_{\mathfrak r}(f)\bmod\Lp$ with the reductions modulo $\ell$ of the characteristic polynomials of $T_{\mathfrak r}$ on each orbit of $S_2(\q^2\n\p)^\new$, until a single orbit remains;
\item apply Test~\ref{test:dihedral}; if $\rhobar_{f,\Lp}$ has big image, the congruence is safe in both directions by Proposition~\ref{prop:nonsolvable} and Theorem~\ref{thm:BD}, and we join $[f]$ and $[g]$ by an edge.
\end{enumerate}
\end{procedure}

If the congruence prime does not divide $qt$ and the residual image is nonsolvable, Theorem~\ref{thm:BD} shows that $g$ can be taken with the same type at $\q$ as $f$, so the set of candidates is closed under these congruences. We display the graphs up to twist by $\psi_\q$ (twisting preserves safe congruences), omitting isolated vertices and, when two orbits are linked modulo several primes, recording only one.

For the last step we use the following consequence of~\cite[Thm.~1.1]{AKT21} and of~\cite{DF15}.

\begin{corollary}\label{cor:AKT}
Let $f$ be a newform over $F$ of weight $2$ and trivial nebentypus.
\begin{enumerate}[label=(\alph*)]
\item If for some prime $\Lp$ of $K_f$ with residue field of cardinality $5$, $7$ or $9$ the representation $\rhobar_{f,\Lp}$ has big image, then $f$ satisfies base change to every totally real finite Galois $F'/F$.
\item If $f$ has rational coefficients and is Steinberg at some prime, then $f$ corresponds to an elliptic curve over $F$~\cite[Thm.~2.6]{RV23} and satisfies base change to every totally real finite Galois $F'/F$~\cite{DF15}.
\end{enumerate}
\end{corollary}

\begin{proof}
For (a): $\rhobar_{f,\Lp}|_{G_{F'}}$ has nonsolvable image (Proposition~\ref{prop:nonsolvable}), hence is modular by~\cite[Thm.~1.1]{AKT21}, and $\rho_{f,\Lp}|_{G_{F'}}$ is a weight-$2$ lift, hence modular by Theorem~\ref{thm:BD}; for residue field $\F_5$ the condition on $\PSL_2(\F_5)$ is unnecessary because $\det\rhobar=\bar\chi_5$.
\end{proof}

When the coefficient fields of the candidates do not contain primes with such residue fields (for instance, $\Q(\zeta_{11})^+\subseteq K_f$ forces residue fields of size at least $3^5$ above~$3$), we link a candidate by a safe congruence to an auxiliary newform in the same space with small coefficient field. To certify such a congruence without Sturm bounds, we use the method of~\cite[\S6]{Bil+23}, implemented in~\cite{Bil+24}: if two newforms in a space $S$ have the same eigenvalues modulo $\ell$ for a set $T$ of Hecke operators and the corresponding system of eigenvalues has multiplicity one in the socle of $S\otimes\F_\ell$ as a $\F_\ell[T]$-module, then the two forms are congruent modulo~$\ell$. Big image is then checked by hand from the orders of projective Frobenius elements, using the subgroup lattice of $\PGL_2(\F_q)$ and the following elementary fact.

\begin{lemma}\label{lem:projorder}
If $A\in\GL_2(K)$ has eigenvalues $\lambda_1\ne\lambda_2$, the order of $A$ in $\PGL_2(K)$ equals the order of $\lambda_2/\lambda_1$.
\end{lemma}

\begin{lemma}\label{lem:subgroups}
Let $H$ be a subgroup of $\PGL_2(\F_q)$.
\begin{enumerate}[label=(\alph*)]
\item ($q=5$) If $H$ has elements of orders $4$ and $6$, then $H=\PGL_2(\F_5)$.
\item ($q=7$) If $H$ has elements of orders $8$ and $3$, then $H\supseteq\PSL_2(\F_7)$.
\item ($q=9$) If $H$ has elements of orders $4$ and $5$, then $H\supseteq\PSL_2(\F_9)$.
\item ($q=13$) If $H$ has elements of orders $14$ and $12$, then $H=\PGL_2(\F_{13})$.
\item ($q=31$) If $H$ has elements of orders $32$ and $30$, then $H=\PGL_2(\F_{31})$.
\item ($q=43$) If $H$ has elements of orders $44$ and $21$, then $H=\PGL_2(\F_{43})$.
\end{enumerate}
\end{lemma}

\begin{proof}
Inspection of the maximal subgroups of $\PGL_2(\F_q)$: Borel subgroups, normalizers of split and nonsplit Cartan subgroups (dihedral of orders $2(q-1)$ and $2(q+1)$), and $A_4$, $S_4$, $A_5$, $\PSL_2(\F_q)$, subfield subgroups.
\end{proof}

\subsection{\texorpdfstring{$F=\Q(\sqrt{13})$}{F=Q(sqrt 13)}}\label{subsec:Q13}
Here $\q=\p_{43}$, $t=11$, $\p=\p_3$. The candidate orbits (Appendix~\ref{app:Q13}) are
\begin{align*}
S_2(\p_{43}^2)^\new&: [f_8]\leftrightarrow[f_9],\ [f_{12}];\\
S_2(\p_3\p_{43}^2)^\new&: [g_{20}]\leftrightarrow[g_{21}],\ [g_{27}]\leftrightarrow[g_{28}],\ [g_{22}],\ [g_{29}];\\
S_2(\cp3\p_{43}^2)^\new&: [h_{23}]\leftrightarrow[h_{26}],\ [h_{24}]\leftrightarrow[h_{25}],\ [h_{27}]\leftrightarrow[h_{30}];\\
S_2(\p_3\cp3\p_{43}^2)^\new&: [v_{38}]\leftrightarrow[v_{39}],\ [v_{40}]\leftrightarrow[v_{41}],\ [v_{46}]\leftrightarrow[v_{47}],\ [v_{48}]\leftrightarrow[v_{49}],\ [v_{51}]\leftrightarrow[v_{54}],\\
&\phantom{:}\ \ [v_{53}]\leftrightarrow[v_{57}],\ [v_{66}]\leftrightarrow[v_{67}],\ [v_{68}]\leftrightarrow[v_{69}],
\end{align*}
where $\leftrightarrow$ denotes twisting by $\psi_{\p_{43}}$ and an orbit written alone has an inner twist.

\begin{example}\label{ex:Q13}
Let $f_8\in[f_8]$. The ideal $(a_{\p_3}(f_8)^2-16)\OO_{f_8}$ is divisible by primes of degree one above $397$, $3239191$ and $8068589$. For the prime $\Lp\mid397$ we have $a_{\p_5}(f_8)\equiv-11\pmod\Lp$, where $\p_5$ is the prime above $5$, and $X^2+11X+25$ is irreducible over $\F_{397}$, so $\rhobar_{f_8,\Lp}$ is irreducible and there is a congruent newform in $S_2(\p_3\p_{43}^2)^\new$. Test~\ref{test:dihedral} shows that $\rhobar_{f_8,\Lp}$ has big image. Since $X+11$ divides the reduction modulo $397$ of the characteristic polynomial of $T_{\p_5}$ only on the orbit $[g_{28}]$, the congruence is between $[f_8]$ and $[g_{28}]$.
\end{example}

Procedure~\ref{proc:graph} yields the safe congruences of Table~\ref{tab:Q13}. Up to twist, the resulting graph has no isolated vertices and two connected components:
\begin{align*}
C_1&=\{[f_8],[g_{21}],[g_{28}],[v_{40}],[h_{24}],[v_{57}],[v_{54}],[h_{26}],[v_{48}],[v_{38}],[v_{47}]\},\\
C_2&=\{[f_{12}],[g_{29}],[v_{69}],[h_{27}],[v_{67}],[g_{22}]\},
\end{align*}
consisting, respectively, of the orbits with Atkin--Lehner eigenvalue $-1$ and $+1$ at $\p_{43}$ (since $\left(\frac{-1}{43}\right)=-1$, twisting by $\psi_{\p_{43}}$ preserves this sign on supercuspidal forms).

\begin{table}[ht]
\centering\small
\begin{tabular}{@{}llr@{\qquad}llr@{\qquad}llr@{}}
\toprule
$[f]$ & $[g]$ & $\ell$ & $[f]$ & $[g]$ & $\ell$ & $[f]$ & $[g]$ & $\ell$\\
\midrule
$[f_8]$ & $[g_{28}]$ & $397$ & $[h_{24}]$ & $[v_{57}]$ & $1013$ & $[f_{12}]$ & $[g_{29}]$ & $172657$\\
$[f_8]$ & $[g_{21}]$ & $8068589$ & $[h_{24}]$ & $[v_{54}]$ & $7699$ & $[g_{29}]$ & $[v_{69}]$ & $207161224\,4611639049$\\
$[f_8]$ & $[h_{26}]$ & $71917$ & $[h_{26}]$ & $[v_{48}]$ & $4643$ & $[v_{69}]$ & $[h_{27}]$ & $5851$\\
$[f_8]$ & $[h_{24}]$ & $1783$ & $[h_{26}]$ & $[v_{38}]$ & $241$ & $[h_{27}]$ & $[v_{67}]$ & $361637$\\
$[g_{28}]$ & $[v_{40}]$ & $2729$ & $[h_{26}]$ & $[v_{47}]$ & $2663$ & $[v_{67}]$ & $[g_{22}]$ & $9857$\\
\bottomrule
\end{tabular}
\caption{Safe level-raising congruences over $\Q(\sqrt{13})$; $\ell$ is the residue characteristic of the congruence prime.}
\label{tab:Q13}
\end{table}

All candidates have $\Q(\zeta_{11})^+\subseteq K_f$, so Corollary~\ref{cor:AKT} cannot be applied to them directly. We use the auxiliary orbits $[h_1]$ and $[h_{13}]$ of $S_2(\cp3\p_{43}^2)^\new$ (Appendix~\ref{app:Q13}), with $K_{h_1}=\Q$ and $K_{h_{13}}=\Q(\sqrt{17})$.

\begin{lemma}\label{lem:Q13-aux}
Let $\Lp$ be the prime of $\Q(\sqrt{17})$ above $43$ with $a_{\p_2}(h_{13})\equiv10\pmod\Lp$. Then $\rhobar_{h_1,43}$ and $\rhobar_{h_{13},\Lp}$ have projective image $\PGL_2(\F_{43})$. Moreover $[h_{27}]$ is safely congruent to $[h_1]$, and $[h_{26}]$ to $[h_{13}]$, modulo~$43$.
\end{lemma}

\begin{proof}
For any prime $\p_{433}$ above $433$ and the prime $\p_{11}$ above $11$, the projective orders of $\rhobar_{h_1,43}(\Frob_{\p_{433}})$ and $\rhobar_{h_1,43}(\Frob_{\p_{11}})$ are $44$ and $21$; for $h_{13}$ one uses $\p_{263}$ and $\p_{11}$, with the same orders. Lemma~\ref{lem:subgroups}(f) gives the first claim. With $T=\{T_\mathfrak r:\Nm\mathfrak r<80\}$ acting on $S_2(\cp3\p_{43}^2,\F_{43})^\new$, the systems of eigenvalues of $h_1$ and $h_{27}$ modulo suitable primes above $43$ coincide, as do those of $h_{13}$ and $h_{26}$, and both have multiplicity one in the socle; hence the congruences hold. They are safe by Proposition~\ref{prop:nonsolvable} and Theorem~\ref{thm:BD}.
\end{proof}

\begin{proof}[Proof of Theorem~\ref{thm:examples} for $\Q(\sqrt{13})$]
It suffices to treat $[h_1]$ and $[h_{13}]$. The form $h_1$ has rational coefficients and is Steinberg at $\cp3$, so Corollary~\ref{cor:AKT}(b) applies. For $h_{13}$, let $\Lp_3$ be the prime of $\Q(\sqrt{17})$ above $3$, with residue field $\F_9$: for any primes $\p_{433}\mid433$ and $\p_{263}\mid263$, the projective orders of $\rhobar_{h_{13},\Lp_3}(\Frob_{\p_{433}})$ and $\rhobar_{h_{13},\Lp_3}(\Frob_{\p_{263}})$ are $5$ and $4$, so the image is big by Lemma~\ref{lem:subgroups}(c), and Corollary~\ref{cor:AKT}(a) applies.
\end{proof}

\subsection{\texorpdfstring{$F=\Q(\sqrt{37})$}{F=Q(sqrt 37)}}\label{subsec:Q37}
Here $\q=\p_7$, $t=4$, $\p=\p_3$; since $\Q(\zeta_4)^+=\Q$, only the first two parts of Test~\ref{test:sc} are used. The candidates are
\begin{align*}
S_2(\p_7^2)^\new&: [f_4],\ [f_6];\qquad S_2(\p_3\p_7^2)^\new: [g_2]\leftrightarrow[g_4],\ [g_7],\ [g_8],\ [g_9],\ [g_{14}];\\
S_2(\cp3\p_7^2)^\new&: [h_8]\leftrightarrow[h_{10}],\ [h_{11}]\leftrightarrow[h_{12}];\\
S_2(\p_3\cp3\p_7^2)^\new&: [v_7]\leftrightarrow[v_{10}],\ [v_8]\leftrightarrow[v_{11}],\ [v_{20}]\leftrightarrow[v_{21}],\ [v_{22}]\leftrightarrow[v_{23}],\ [v_{26}]\leftrightarrow[v_{27}].
\end{align*}
Procedure~\ref{proc:graph} gives the safe congruences $[h_{11}]$--$[v_{23}]$ ($\ell=73$), $[h_{11}]$--$[v_{27}]$ ($281$), $[g_{14}]$--$[v_{22}]$ ($31$) and $[h_8]$--$[v_{21}]$ ($13$). Up to twist, the graph has the two components $\{[h_8],[v_{21}]\}$ and $\{[g_{14}],[v_{23}],[h_{11}],[v_{27}]\}$ and the isolated vertices $[f_4]$, $[f_6]$, $[g_2]$, $[g_7]$, $[g_8]$, $[g_9]$, $[v_7]$, $[v_8]$.

\begin{proof}[Proof of Theorem~\ref{thm:examples} for $\Q(\sqrt{37})$]
It suffices to treat $[f_4],[f_6],[g_2],[g_7],[g_8],[g_9],[h_8],[h_{11}],[v_7],[v_8]$. The forms $g_2,v_7,v_8$ have rational coefficients and are Steinberg at a prime above $3$, so Corollary~\ref{cor:AKT}(b) applies. Each of the remaining forms has a prime $\Lp$ of degree one above $7$ in its coefficient field, specified as follows ($\p_5$, $\p_{13}$ denote the primes above $5$ and $13$): $a_{\p_{13}}(g_7)\equiv-1$, $a_{\p_5}(f_4)\equiv4$, $a_{\p_5}(f_6)\equiv-1$, $a_{\p_5}(g_9)\equiv4$, $a_{\p_5}(h_{11})\equiv3\pmod\Lp$, and $\Lp$ is the unique degree-one prime above $7$ for $h_8$. For $g_8$, whose coefficient field is $\Q(\sqrt2)$, $\Lp$ is either of the two primes above $7$. Choosing any primes $\p_{41},\p_{53},\p_{67},\p_{127},\p_{173},\p_{181}$ above the corresponding split rational primes (for $g_8$ we take $\p_{41}=(3w-8)$ and $\p_{67}=(4w-11)$, where $a_{\p_{41}}(g_8)=-8$ and $a_{\p_{67}}(g_8)=-16$), the following Frobenius elements have projective orders $8$ and $3$ in $\PGL_2(\F_7)$:
\begin{center}\small
\begin{tabular}{@{}llllllll@{}}
\toprule
 & $f_4$ & $f_6$ & $g_7$ & $g_8$ & $g_9$ & $h_8$ & $h_{11}$\\
\midrule
order $8$ & $\Frob_{\p_{41}}$ & $\Frob_{\p_{41}}$ & $\Frob_{\p_{181}}$ & $\Frob_{\p_{41}}$ & $\Frob_{\p_{41}}$ & $\Frob_{\p_{41}}$ & $\Frob_{\p_{173}}$\\
order $3$ & $\Frob_{\p_{127}}$ & $\Frob_{\p_{53}}$ & $\Frob_{\p_{13}}$ & $\Frob_{\p_{67}}$ & $\Frob_{\p_{67}}$ & $\Frob_{\p_{127}}$ & $\Frob_{\p_5}$\\
\bottomrule
\end{tabular}
\end{center}
By Lemma~\ref{lem:subgroups}(b) the residual images are big, and Corollary~\ref{cor:AKT}(a) applies. For $g_8$ we used the Hecke eigenvalues of the LMFDB newform \texttt{2.2.37.1-147.4-g}~\cite{LMFDB}, which is $[g_8]$: it is the unique orbit of dimension $2$ in $S_2(\p_3\p_7^2)^\new$ with Atkin--Lehner eigenvalue $+1$ at $\p_7$, and $\Tr(a_{\p_{23}})=4$. Since the two eigenvalues used are rational, the result does not depend on the choice of $\Lp$.
\end{proof}

\subsection{\texorpdfstring{$F=\Q(\sqrt5)$}{F=Q(sqrt 5)}}\label{subsec:Q5}
Here $\q=\p_{31}$, $t=32$, $\p=\p_{11}$. The candidates are $[f_6]$ in $S_2(\p_{31}^2)^\new$; $[g_{25}]\leftrightarrow[g_{28}]$ in $S_2(\p_{11}\p_{31}^2)^\new$; $[h_{21}]$, $[h_{27}]$ in $S_2(\cp{11}\p_{31}^2)^\new$; and $[v_{67}]\leftrightarrow[v_{70}]$, $[v_{68}]\leftrightarrow[v_{69}]$ in $S_2(\p_{11}\cp{11}\p_{31}^2)^\new$. The safe congruences found are
\begin{gather*}
[f_6]\text{--}[g_{25}]\ (449),\quad [f_6]\text{--}[h_{27}]\ (2207),\quad [g_{25}]\text{--}[v_{70}]\ (1627201),\\
[g_{25}]\text{--}[v_{68}]\ (271969),\quad [h_{21}]\text{--}[v_{70}]\ (29633),\quad [h_{27}]\text{--}[v_{68}]\ (709307041),
\end{gather*}
so up to twist the graph is connected, and it suffices to prove base change for $[g_{25}]$. We use the auxiliary orbit $[g_2]$ of $S_2(\p_{11}\p_{31}^2)^\new$, with rational coefficients (Appendix~\ref{app:Q5}); it is Steinberg at $\p_{11}$, so it satisfies base change by Corollary~\ref{cor:AKT}(b).

\begin{lemma}
$[g_{25}]$ is safely congruent to $[g_2]$ modulo $31$. Hence Theorem~\ref{thm:examples} holds for $\Q(\sqrt5)$.
\end{lemma}

\begin{proof}
There is a degree-one prime $\Lp\mid31$ of $K_{g_{25}}$ such that $a_\mathfrak r(g_2)\equiv a_\mathfrak r(g_{25})\pmod\Lp$ for all $\Nm\mathfrak r<80$, and the multiplicity-one argument of Lemma~\ref{lem:Q13-aux} certifies the congruence. For split primes $\p_{79}\mid79$ and $\p_{229}\mid229$, the projective orders of $\rhobar_{g_2,31}(\Frob_{\p_{79}})$ and $\rhobar_{g_2,31}(\Frob_{\p_{229}})$ are $32$ and $30$, so the projective image is $\PGL_2(\F_{31})$ by Lemma~\ref{lem:subgroups}(e), and the congruence is safe by Proposition~\ref{prop:nonsolvable} and Theorem~\ref{thm:BD}.
\end{proof}

\subsection{\texorpdfstring{$F=\Q(\sqrt2)$}{F=Q(sqrt 2)}}\label{subsec:Q2}
Here $\q=\p_7$, $t=4$, $\p=\p_{31}$. The candidates are
\begin{align*}
S_2(\p_7^2)^\new&: [f_1];\qquad S_2(\p_{31}\p_7^2)^\new: [g_3],\ [g_4],\ [g_{11}],\ [g_{12}];\\
S_2(\cp{31}\p_7^2)^\new&: [h_1]\leftrightarrow[h_8],\ [h_{12}]\leftrightarrow[h_{13}],\ [h_{15}]\leftrightarrow[h_{16}];\\
S_2(\p_{31}\cp{31}\p_7^2)^\new&: [v_3]\leftrightarrow[v_5],\ [v_{21}]\leftrightarrow[v_{22}],\ [v_{23}]\leftrightarrow[v_{24}],\ [v_{33}]\leftrightarrow[v_{34}],\ [v_{35}]\leftrightarrow[v_{36}].
\end{align*}
The safe congruences found are listed in Table~\ref{tab:Q2}. Up to twist, the graph has the isolated vertex $[v_3]$ and the components
\[
\{[g_{11}],[v_{22}],[h_1],[v_{23}],[g_4],[h_{12}]\},\qquad \{[g_{12}],[v_{33}],[h_{15}],[f_1],[v_{36}],[g_3]\}.
\]

\begin{table}[ht]
\centering\small
\begin{tabular}{@{}llr@{\qquad}llr@{}}
\toprule
$[f]$ & $[g]$ & $\ell$ & $[f]$ & $[g]$ & $\ell$\\
\midrule
$[f_1]$ & $[h_{15}]$ & $17$ & $[h_1]$ & $[v_{22}]$ & $13$\\
$[g_{11}]$ & $[v_{22}]$ & $31400951$ & $[h_1]$ & $[v_{23}]$ & $19$\\
$[g_4]$ & $[v_{23}]$ & $487$ & $[h_{12}]$ & $[v_{23}]$ & $26029$\\
$[g_{12}]$ & $[v_{33}]$ & $202783$ & $[h_{15}]$ & $[v_{33}]$ & $38294497$\\
$[g_3]$ & $[v_{36}]$ & $8086647$ & $[h_{15}]$ & $[v_{36}]$ & $1399$\\
\bottomrule
\end{tabular}
\caption{Safe level-raising congruences over $\Q(\sqrt2)$.}
\label{tab:Q2}
\end{table}

\begin{proof}[Proof of Theorem~\ref{thm:examples} for $\Q(\sqrt2)$]
It suffices to treat $[h_1]$, $[h_{15}]$ and $[v_3]$. The form $h_1$ has rational coefficients; take $\Lp=(7)$. For $h_{15}$ take the degree-one prime $\Lp\mid7$ with $a_{\p_3}(h_{15})\equiv5\pmod\Lp$, where $\p_3$ is the prime above $3$. For split primes $\p_{167},\p_{281},\p_{367},\p_{479}$, the projective orders of $\rhobar_{h_1,\Lp}(\Frob_{\p_{479}})$, $\rhobar_{h_1,\Lp}(\Frob_{\p_{281}})$ are $8$ and $3$, and those of $\rhobar_{h_{15},\Lp}(\Frob_{\p_{167}})$, $\rhobar_{h_{15},\Lp}(\Frob_{\p_{367}})$ are $8$ and $6$; by Lemma~\ref{lem:subgroups}(b), both images are big. For $v_3$, with $K_{v_3}=\Q(\sqrt5)$ and $\Lp_5$ the prime above $5$, the projective orders of $\rhobar_{v_3,\Lp_5}(\Frob_{\p_{167}})$ and $\rhobar_{v_3,\Lp_5}(\Frob_{\p_{137}})$ are $6$ and $4$, so the image is $\PGL_2(\F_5)$ by Lemma~\ref{lem:subgroups}(a). In all three cases Corollary~\ref{cor:AKT}(a) applies.
\end{proof}

\subsection{\texorpdfstring{$F=\Q(\sqrt{61})$}{F=Q(sqrt 61)}}\label{subsec:Q61}
Here $\q=\p_{13}$, $t=7$, $\p=\p_3$. The candidates are
\begin{align*}
S_2(\p_{13}^2)^\new&: [f_{10}]\leftrightarrow[f_{11}];\qquad S_2(\p_3\p_{13}^2)^\new: [g_{14}]\leftrightarrow[g_{17}],\ [g_{18}]\leftrightarrow[g_{19}];\\
S_2(\cp3\p_{13}^2)^\new&: [h_{17}]\leftrightarrow[h_{20}],\ [h_{21}]\leftrightarrow[h_{22}];\\
S_2(\p_3\cp3\p_{13}^2)^\new&: [v_{21}]\leftrightarrow[v_{30}],\ [v_{22}]\leftrightarrow[v_{27}],\ [v_{25}]\leftrightarrow[v_{26}],\ [v_{48}]\leftrightarrow[v_{49}],\\
&\phantom{:}\ \ [v_{54}]\leftrightarrow[v_{57}],\ [v_{55}]\leftrightarrow[v_{56}],\ [v_{58}]\leftrightarrow[v_{59}].
\end{align*}
The safe congruences found are
\begin{gather*}
[f_{10}]\text{--}[g_{17}]\ (2423),\quad [f_{10}]\text{--}[g_{19}]\ (48677),\quad [f_{10}]\text{--}[h_{21}]\ (10680977),\quad [g_{17}]\text{--}[v_{54}]\ (14827),\\
[g_{17}]\text{--}[v_{59}]\ (132019),\quad [g_{19}]\text{--}[v_{55}]\ (337),\quad [g_{19}]\text{--}[v_{49}]\ (139),\quad [h_{17}]\text{--}[v_{59}]\ (8153039),\\
[h_{17}]\text{--}[v_{55}]\ (167),\quad [h_{21}]\text{--}[v_{54}]\ (251),\quad [h_{21}]\text{--}[v_{49}]\ (461).
\end{gather*}
Up to twist, the graph has one component containing $[f_{10}]$ and the isolated vertices $[v_{21}]$, $[v_{22}]$, $[v_{25}]$.

\begin{proof}[Proof of Theorem~\ref{thm:examples} for $\Q(\sqrt{61})$]
The newform $f_1\in S_2(\p_{13}^2)^\new$ with rational coefficients (Appendix~\ref{app:Q61}) corresponds to the elliptic curve with LMFDB label \texttt{169.2-a}~\cite{LMFDB}, so it satisfies base change by~\cite[Thm.~3]{DF15}. There is a prime $\Lp\mid13$ of $K_{f_{10}}$ such that $a_\mathfrak r(f_1)\equiv a_\mathfrak r(f_{10})\pmod\Lp$ for all $\Nm\mathfrak r<108$, and the multiplicity-one argument certifies the congruence. For split primes $\p_{83}\mid83$, $\p_{163}\mid163$, the projective orders of $\rhobar_{f_1,13}(\Frob_{\p_{83}})$ and $\rhobar_{f_1,13}(\Frob_{\p_{163}})$ are $14$ and $12$, so the image is $\PGL_2(\F_{13})$ by Lemma~\ref{lem:subgroups}(d), and the congruence is safe. Hence the main component satisfies base change.

The forms $v_{21},v_{22},v_{25}$ have coefficient field $\Q(\zeta_7)^+$, with a unique degree-one prime $\Lp\mid7$. For split primes $\p_{167},\p_{269},\p_{379},\p_{461},\p_{491}$ and the prime $\p_{11}$ above $11$, the pairs $(\Frob_{\p_{167}},\Frob_{\p_{11}})$ for $v_{21}$, $(\Frob_{\p_{269}},\Frob_{\p_{491}})$ for $v_{22}$ and $(\Frob_{\p_{461}},\Frob_{\p_{379}})$ for $v_{25}$ have projective orders $8$ and $3$; by Lemma~\ref{lem:subgroups}(b) and Corollary~\ref{cor:AKT}(a) these orbits satisfy base change.
\end{proof}
\section{The first half of the chain: a Rayuela-type reduction}\label{sec:rayuela}

In this section $F$ is an arbitrary totally real field and $F'/F$ a totally real finite Galois extension. We prove the following.

\begin{theorem}\label{thm:rayuela}
Let $f$ be a Hilbert newform over $F$ with trivial nebentypus, odd level $\n$ and weights $\vec k=(k_\tau)_\tau$ that are all even and $\ge2$. Then $f$ is $F'$-safely connected either to a CM newform, in which case $f$ satisfies base change to $F'$, or to a newform $h_\infty$ of some even parallel weight and level $\q^2$, where $\q$ is a prime of $F$ of degree one over $\Q$ that is split in $F'$, and $\q$ is a good dihedral prime for $h_\infty$ (Definition~\ref{def:gooddihedral}).
\end{theorem}

If a CM form appears in a chain we stop (Remark~\ref{rem:CM}); hence we assume throughout that no newform in the chains below has CM. The proof follows~\cite{DP15} and~\cite{Die12}, in three steps.

\subsection{Step 0: the first good dihedral prime}

\begin{lemma}\label{lem:step0-a}
There is a safe congruence between $f$ and a newform $f_0\in S_{\tilde k}(\n)$ of some even parallel weight $\tilde k$.
\end{lemma}

\begin{proof}
Since $f$ is not CM, by~\cite[Thm.~3.8]{Dim05} for all but finitely many $p_0$ there is $\iota\colon K_f\hookrightarrow\Qbar_{p_0}$ with $\rhobar_{f,\iota}$ of big image. Choose such a $p_0>7$, prime to $\Nm(\n)$ and split in $F'$. By~\cite[Thm.~1.1]{DR18}, $\rhobar_{f,\iota}$ has a modular crystalline lift $\rho_{f_0,\iota'}$ with $f_0$ of level $\n$ and some even parallel weight. The congruence is safe by Proposition~\ref{prop:nonsolvable} and Theorem~\ref{thm:MLT-split}, since $p_0$ splits in $F'$.
\end{proof}

\begin{lemma}\label{lem:step0-b}
There is a safe congruence between $f_0$ and a newform $f_1\in S_2(\n\ell_0,\omega_{\ell_0}^{\tilde k-2})$, where $\ell_0>\tilde k+1$ is a rational prime split in $F'$, $\ell_0\equiv3\pmod4$, and the type of $f_1$ at each prime above $\ell_0$ is $(\omega_{\ell_0}^{\tilde k-2}\oplus1,0)$. The nebentypus $\omega_{\ell_0}^{\tilde k-2}$ has odd order.
\end{lemma}

\begin{proof}
Choose $\ell_0$ larger than $7$, $\Nm(\n)$ and $\tilde k+1$, completely split in $F'$, with $\ell_0\equiv3\pmod4$ and $\rhobar_{\ell_0}:=\rhobar_{f_0,\iota}$ of big image for some $\iota$; this is possible by Chebotarev, since $F'$ is totally real and hence disjoint from $\Q(i)$. At each $v\mid\ell_0$, $\rho_{f_0,\iota}|_{G_{F_v}}$ is a crystalline representation of $G_{\Q_{\ell_0}}$ in the Fontaine--Laffaille range, so $\rhobar_{\ell_0}|_{G_{F_v}}$ has a weight-$2$ lift of type $(\omega_{\ell_0}^{\tilde k-2}\oplus1,0)$~\cite[\S3.2.2]{KW09b}. Taking these local lifts at $v\mid\ell_0$ and the restrictions of $\rho_{f_0,\iota}$ elsewhere, Theorem~\ref{thm:BD} provides $f_1$. The order of $\omega_{\ell_0}^{\tilde k-2}$ is $(\ell_0-1)/\gcd(\ell_0-1,\tilde k-2)$, which is odd because $\tilde k$ is even and $\ell_0\equiv3\pmod4$. The congruence is safe by Proposition~\ref{prop:nonsolvable} and Theorem~\ref{thm:MLT-split}.
\end{proof}

\begin{proposition}\label{prop:gooddihedral}
Let $\m$ be an ideal of $F$, $\q$ a prime of odd residue characteristic $q$, and $f$ a newform of level $\m\q^2$. Let $B>\max\{\Nm(\m),7\}$ and assume that $\q$ splits in every quadratic extension of $F$ ramified only at primes above rational primes $<B$, and that $f$ is unramified supercuspidal at $\q$, induced from a character of order $t^r$ on inertia, where $t>B$ is a prime with $t\mid q+1$, $t\nmid q-1$. Then for every odd prime $p<B$ and every $\iota\colon K_f\hookrightarrow\Qbar_p$, the representation $\rhobar_{f,\iota}$ has nonsolvable image.
\end{proposition}

\begin{proof}
Since $p\ne q,t$, the restriction of $\rhobar_{f,\iota}$ to $G_{F_\q}$ is irreducible, induced from a character of order $t^r$ on inertia. Hence $\rhobar_{f,\iota}$ is irreducible and, by Proposition~\ref{prop:order}, its projective image contains an element of order $\ge t>7$; this excludes the exceptional groups and $\PGL_2(\F_3)$. If $\rhobar_{f,\iota}\simeq\Ind_K^F\alpha$ were dihedral, $K/F$ would be ramified only at primes dividing $\m p$ (not at $\q$, since $t$ is odd), so $\q$ would split in $K$ and $\rhobar_{f,\iota}|_{G_{F_\q}}$ would be reducible, a contradiction.
\end{proof}

\begin{definition}\label{def:gooddihedral}
In the situation of Proposition~\ref{prop:gooddihedral} we say that $\q$ is a \emph{good dihedral prime} of $f$ for the bound $B$.
\end{definition}

\begin{remark}\label{rem:gooddihedral35}
If $f$ has a good dihedral prime, its mod $3$ and mod $5$ representations have projective image strictly larger than $\PGL_2(\F_3)$ and $\PSL_2(\F_5)$ (which have no elements of order $>5$), hence nonsolvable and different from $\PSL_2(\F_5)$. Thus Proposition~\ref{prop:nonsolvable} and Theorem~\ref{thm:BD} can be used in residual characteristics $3$ and $5$.
\end{remark}

\begin{lemma}[{cf.~\cite[Prop.~4.8]{DP15}, \cite[Lemma~3.3]{Die12}}]\label{lem:choose-tq}
Let $f$ be a non-CM newform of weight $2$ and level $\m$, and let $B>\max\{7,\Nm(\m)\}$. There is a rational prime $t\equiv1\pmod4$, $t>B$, split in $F'$ and in $K_f$, with $\Pp\rho_{f,\iota_t}(G_F)=\PGL_2(\F_t)$ for some $\iota_t$, and a rational prime $q\nmid\Nm(\m)$ such that:
\begin{enumerate}[label=(\roman*)]
\item $q$ splits completely in the compositum $E$ of all quadratic extensions of $F$ ramified only above rational primes $<B$;
\item $q\equiv1\pmod8$ and $q\equiv-1\pmod t$;
\item $q$ splits in $F'$;
\item for some prime $\q\mid q$ of $F$, $\rhobar_{f,\iota_t}(\Frob_\q)$ has eigenvalues $1$ and $-1$.
\end{enumerate}
\end{lemma}

\begin{proof}
By~\cite[Thm.~3.8]{Dim05} and Chebotarev, choose $t$ large, split in the compositum of $F'$, $\Q(i)$ and $K_f$, with $\rhobar_{f,\iota_t}$ of projective image $\PGL_2(\F_t)$ and such that $\PGL_2(\F_t)$ is not a quotient of $\Gal(F'E(\zeta_8)/F)$. Let $K$ be the field cut out by $\Pp\rhobar_{f,\iota_t}$ and $M=K\cap F'E(\zeta_8)$. Then $M=F$ or $M$ is the fixed field of $\PSL_2(\F_t)$. Since $t\equiv1\pmod4$, the image of a complex conjugation $c$ lies in $\PSL_2(\F_t)$; hence in both cases there are elements of $\Gal(KF'E(\zeta_8)(\zeta_t)/F)$ acting as $c$ on $K$, trivially on $F'E(\zeta_8)$ and as $-1$ on $\Q(\zeta_t)$ (the last field is disjoint from the others, since they are unramified at $t$). Chebotarev gives $q$.
\end{proof}

\begin{corollary}\label{cor:step0-c}
Let $B_0>\max\{7,\Nm(\n\ell_0)\}$ and let $(t_0,\iota_{t_0},q_0)$ be as in Lemma~\ref{lem:choose-tq} for $f_1$. There is a safe congruence modulo $t_0$ between $f_1$ and a newform $f_2\in S_2(\n\ell_0\q_0^2,\omega_{\ell_0}^{\tilde k-2})$, where $\q_0\mid q_0$ is a good dihedral prime of $f_2$ for $B_0$, of degree one over $\Q$ and split in $F'$.
\end{corollary}

\begin{proof}
By (iv) and $q_0\equiv-1\pmod{t_0}$, $\rhobar_{f_1,\iota_{t_0}}|_{G_{F_{\q_0}}}$ has a weight-$2$ lift of unramified supercuspidal type induced from a character of $t_0$-power order on inertia. Applying Theorem~\ref{thm:BD} with this local lift at $\q_0$ and the given restrictions elsewhere yields $f_2$; by (i) and (ii), $\q_0$ is a good dihedral prime. The congruence is safe by Proposition~\ref{prop:nonsolvable} and Theorem~\ref{thm:BD}.
\end{proof}

\begin{lemma}\label{lem:step0-d}
There is a safe chain from $f_2$ to a newform $f_3\in S_2(\n\ell_0\q_0^2)$ with trivial nebentypus, Steinberg at most at the primes above $\ell_0$, with $\q_0$ a good dihedral prime.
\end{lemma}

\begin{proof}
Let $r=r_1^{s_1}\cdots r_m^{s_m}$ be the (odd) order of $\omega_{\ell_0}^{\tilde k-2}$. Taking $B_0>r$, the representations $\rhobar_{f_2,\iota_{r_1}}$ have nonsolvable image, and a minimal lift (Theorem~\ref{thm:BD}) removes the $r_1$-part of the character in the type at the primes above $\ell_0$ and of the nebentypus. Repeating with $r_2,\dots,r_m$ we reach $f_3$, whose type above $\ell_0$ is $(1\oplus1,N)$. Each congruence is safe by Proposition~\ref{prop:nonsolvable} and Theorem~\ref{thm:BD}.
\end{proof}

\subsection{Step 1: ramification swapping}
Write $\Nm(\n)=p_1^{a_1}\cdots p_M^{a_M}$, set $\n^{(0)}=\n$ and let $\n^{(i)}$ be the largest divisor of $\n^{(i-1)}$ prime to $p_i$; thus $\n^{(M)}=\OO_F$.

\begin{lemma}\label{lem:swap}
Let $g_{i-1}\in S_2(\n^{(i-1)}\ell_0\q_0^2\cdots\ell_{i-1}\q_{i-1}^2)$ have the good dihedral prime $\q_{i-1}$ for a bound $B_{i-1}>p_i$. Then $g_{i-1}$ is safely connected to a newform $g_i\in S_2(\n^{(i)}\ell_0\q_0^2\cdots\ell_i\q_i^2)$, where $\ell_i$ is a rational prime split in $F'$, $g_i$ is Steinberg at most above $\ell_i$, and $\q_i$ is a good dihedral prime of $g_i$, of degree one and split in $F'$, for a bound $B_i>B_{i-1}$.
\end{lemma}

\begin{proof}
The representation $\rhobar_{g_{i-1},\iota_{p_i}}$ has nonsolvable image, so by~\cite[Thm.~1.1]{DR18} it has a modular lift that is crystalline above $p_i$, attached to some $g_{i-1}'$ of even parallel weight $k_i$ and level $\n^{(i)}\ell_0\q_0^2\cdots$. This congruence is safe by Theorem~\ref{thm:BD} applied to $\rho_{g_{i-1}}|_{G_{F'}}$ (weight $2$) and Proposition~\ref{prop:nonsolvable}. Then we repeat Lemma~\ref{lem:step0-b} (with a new prime $\ell_i$), Corollary~\ref{cor:step0-c} (with a new triple $(t_i,\iota_{t_i},q_i)$ for a bound $B_i>\max\{7,\Nm(\n^{(i)}\ell_0\q_0\cdots\ell_i)\}$) and Lemma~\ref{lem:step0-d}.
\end{proof}

Starting from $g_0=f_3$ and applying Lemma~\ref{lem:swap} $M$ times, we obtain:

\begin{proposition}\label{prop:swap}
$f_3$ is safely connected to a newform $g_M\in S_2(\ell_0\q_0^2\ell_1\q_1^2\cdots\ell_M\q_M^2)$, where the $\ell_i$ are rational primes split in $F'$, $g_M$ is Steinberg at most above each $\ell_i$, and the $\q_i$ are degree-one primes split in $F'$ that are good dihedral primes of $g_M$ for bounds $B_0<\dots<B_M$.
\end{proposition}

\subsection{Step 2: ramification killing}

\begin{lemma}\label{lem:kill}
$g_M$ is safely connected to a newform $h_\infty\in S_{k'}(\q_M^2)$ of some even parallel weight $k'$, with $\q_M$ a good dihedral prime. This proves Theorem~\ref{thm:rayuela}.
\end{lemma}

\begin{proof}
Let $q_i$ be the residue characteristic of $\q_i$. Since $\q_M$ is a good dihedral prime of $g_M$ for a bound $B_M$ larger than all of $\ell_0,q_0,\dots,q_{M-1},\ell_M$, the residual representations of $g_M$ at these primes have nonsolvable image. Taking successively crystalline lifts~\cite[Thm.~1.1]{DR18} at $\ell_0,q_0,\ell_1,\dots,q_{M-1},\ell_M$ removes these primes from the level one at a time, keeping $\q_M^2$, so the residual images remain nonsolvable at every step. Since all these primes split in $F'$, each congruence is safe by Proposition~\ref{prop:nonsolvable} and Theorem~\ref{thm:MLT-split}. The last newform is $h_\infty$.
\end{proof}

Applying Lemmas~\ref{lem:step0-b}, \ref{lem:choose-tq} and Corollary~\ref{cor:step0-c} once more to $h_\infty$, we obtain the form in which we use Theorem~\ref{thm:rayuela}.

\begin{corollary}\label{cor:rayuela}
Let $f$ be as in Theorem~\ref{thm:rayuela}. Then $f$ is safely connected either to a CM form or to a newform $f_\infty\in S_2(\q^2\ell_\infty\q_\infty^2)$ with trivial nebentypus, where $\ell_\infty$ is a rational prime split in $F'$, $f_\infty$ is Steinberg at most above $\ell_\infty$, $\q$ and $\q_\infty$ are degree-one primes of $F$ split in $F'$, and $\q_\infty$ is a good dihedral prime of $f_\infty$ (for a bound larger than $7$ and the norms of all primes in the level).
\end{corollary}

\subsection{A refinement of the Rayuela theorem of Dieulefait--Pacetti}
Taking $F'=F$, the notion of $F$-safe congruence is the one used in~\cite{DP15}. The proof above yields the following version of~\cite[Thm.~2.2]{DP15}, without the ``Assumption~1'' made there.

\begin{theorem}\label{thm:DPrefined}
Let $f,g$ be Hilbert newforms over a totally real field $F$, with trivial nebentypus, odd levels and even weights $\ge2$. Then $f$ and $g$ are $F$-safely connected, respectively, to newforms $f_\infty$ and $g_\infty$ lying in a common space $S_2(\q^2\p)$, where $\q$ is a prime of $F$ of degree one and $p$ is a rational prime split in $F$.
\end{theorem}

\begin{proof}[Sketch of proof]
Run the proof of Theorem~\ref{thm:rayuela} and Corollary~\ref{cor:rayuela} for $f$ and $g$ simultaneously. The auxiliary primes can be chosen simultaneously: the conditions on $\ell_i$ (big image for both forms, $\ell_i>\max\{7,k+1,k'+1,\Nm(\n),\Nm(\n')\}$, $\ell_i$ split in $F$, $\ell_i\equiv3\pmod4$) are compatible; for $t$ we require big projective image $\PGL_2(\F_t)$ for both forms and $t$ split in $F\Q(i)K_fK_g$. For $q$, one applies Chebotarev to the field cut out by $\Pp\rhobar_f\times\Pp\rhobar_g$: the images of complex conjugations lie in $\PSL_2(\F_t)\times\PSL_2(\F_t)$ because $t\equiv1\pmod4$, and a complex conjugation of the compositum restricts to complex conjugations of both factors.

It remains to deal with CM forms, at which no good dihedral prime can be introduced. Suppose $\tilde f$ has CM by $E/F$ and a character $\psi$. Choose $p$ larger than $k_0+1$, split in $F$, and such that $\Q(\zeta_p)$ is disjoint from $F^\psi E$, where $F^\psi$ is the field cut out by $\psi$; then $\rhobar_{\tilde f,\iota_p}$ is dihedral but not bad dihedral, and Lemma~\ref{lem:step0-a} still provides a safe congruence. The same choice (with $\ell_0\equiv3\pmod4$) makes Lemma~\ref{lem:step0-b} work if the parallel-weight form has CM. If the weight-$2$ form $\tilde f_2$ (of level $\n'$) still has CM by $E/F$, we introduce a Steinberg prime as in~\cite[Prop.~4.5]{DP15}: choose $\ell_{\mathrm{aux}}$ as above and, by Chebotarev, a prime $\mathfrak r$ with $\Nm(\mathfrak r)>\max\{7,\Nm(\n'\mathfrak d_F)\}$, $\Nm(\mathfrak r)\equiv-1\pmod{\ell_{\mathrm{aux}}}$ and $\mathfrak r$ inert in $E$ (so $a_\mathfrak r(\tilde f_2)=0$); these conditions are compatible because $E$ is disjoint from $\Q(\zeta_{\ell_{\mathrm{aux}}})$. Level raising gives a safe congruence with a non-CM newform of level $\n'\mathfrak r$, Steinberg at $\mathfrak r$, after which the argument continues as before.
\end{proof}
\section{The second half of the chain: proof of Theorem~\ref{thm:main}}\label{sec:proof}

We keep the notation of Section~\ref{sec:examples} and Table~\ref{tab:data}. Let $F$ be one of the five fields, $F'/F$ a totally real finite Galois extension in which the prime $p$ of Theorem~\ref{thm:main} splits, and $f$ a newform over $F$ of odd level and trivial nebentypus. By Remark~\ref{rem:evenweights}, the weights of $f$ are even. We construct a safe chain from $f$ to a newform satisfying the hypotheses of Theorem~\ref{thm:examples}; as before, we may and do assume that no form in the chain has CM. For each congruence we indicate which result gives condition~(iii) of Definition~\ref{def:safe}; condition~(ii) always holds because the second representation is constructed as a modular lift.

\subsection{\texorpdfstring{$F=\Q(\sqrt2)$}{F=Q(sqrt 2)}, $p=31$}\label{subsec:proofQ2}

\begin{theorem}\label{thm:Q2}
Let $f$ be a newform over $\Q(\sqrt2)$ of odd level and trivial nebentypus, and let $F'/F$ be a totally real finite Galois extension in which $31$ splits completely. Then $f$ satisfies base change to $F'$.
\end{theorem}

\begin{lemma}\label{lem:Q2-1}
$f$ is safely connected to a newform $f_2\in S_4(\q^2\ell_\infty\q_\infty^2)$, where $\q,\ell_\infty,\q_\infty$ are as in Corollary~\ref{cor:rayuela}.
\end{lemma}

\begin{proof}
By Corollary~\ref{cor:rayuela} we reach $f_1\in S_2(\q^2\ell_\infty\q_\infty^2)$. Since $\q_\infty$ is a good dihedral prime, $\rhobar_{f_1,\iota_3}$ has nonsolvable image (Remark~\ref{rem:gooddihedral35}); no prime above $3$ divides the level, so~\cite[Thm.~4.5]{DR18} gives a modular crystalline lift of weight $4$, attached to $f_2$. The congruence is safe by Theorem~\ref{thm:BD} applied to $\rho_{f_1}|_{G_{F'}}$ and Proposition~\ref{prop:nonsolvable}.
\end{proof}

\begin{lemma}\label{lem:Q2-2}
$f_2$ is safely connected to a newform $f_4\in S_2(\p_7^2\cp7\q^2\ell_\infty\q_\infty^2)$ that is unramified supercuspidal at $\p_7$, induced from a character of order $4$ on inertia, and Steinberg at most at $\cp7$.
\end{lemma}

\begin{proof}
We introduce $\p_7$ as a micro good dihedral prime~\cite{Die12}. The representation $\rhobar_7:=\rhobar_{f_2,\iota_7}$ has nonsolvable image. At $\p_7$ we take a weight-$2$ supercuspidal lift as in~\cite[proof of Prop.~3.9]{BD26}, induced from the unramified quadratic extension of $F_{\p_7}\simeq\Q_7$ by a character of order $12$ on inertia; at $\cp7$, the lift of type $(\omega_7^2\oplus1,0)$ of Lemma~\ref{lem:step0-b}; elsewhere, minimal lifts. Theorem~\ref{thm:BD} produces $f_3\in S_2(\p_7^2\cp7\q^2\ell_\infty\q_\infty^2,\omega_7^2)$, whose nebentypus has order $3$. This congruence is safe by Theorem~\ref{thm:BLGGT} and Proposition~\ref{prop:nonsolvable}: $\rho_{f_3}$ is potentially Barsotti--Tate above $7$, and $\rho_{f_2}$ is crystalline above $7$ with weights in the Fontaine--Laffaille range and $7$ unramified in $F$; both are therefore potentially diagonalizable above $7$, also after restriction to $G_{F'}$, so $\rhobar_7$ and $\rhobar_7|_{G_{F'}}$ are potentially diagonalizably automorphic.

Next consider $\rhobar_{f_3,\iota_3}$, which has nonsolvable image because of $\q_\infty$. The character $\omega_7^2$ is trivial modulo $3$, and $\rhobar_{f_3,\iota_3}|_{G_{F_{\p_7}}}$ is induced from a character of order $4$ on inertia. Minimal lifts and Theorem~\ref{thm:BD} give $f_4$, and the congruence is safe by Proposition~\ref{prop:nonsolvable} and Theorem~\ref{thm:BD}.
\end{proof}

\begin{lemma}\label{lem:Q2-3}
$f_4$ is safely congruent, up to twist, to a newform $f_5\in S_{k^\star}(\p_7^2\q^2\ell_\infty\q_\infty^2)$ with $k^\star\in\{(2,2),(2,8)\}$, still unramified supercuspidal at $\p_7$ of order $4$.
\end{lemma}

\begin{proof}
If $f_4$ is unramified at $\cp7$, take $f_5=f_4$. Otherwise $f_4$ is Steinberg at $\cp7$; we twist by the quadratic character $\psi_{\p_7}$ of Lemma~\ref{lem:characters}, which is unramified at $\cp7$ (so $f_4\otimes\psi_{\p_7}$ still has trivial nebentypus), and consider $\rho_7:=\rho_{f_4,\iota_7}\otimes\psi_{\p_7}$ and its reduction $\rhobar_7$. We construct a lift of $\rhobar_7$ with prescribed local components:
\begin{itemize}
\item At $\cp7$: $f_4$ is ordinary with $\rhobar_7|_{I_{\cp7}}\simeq\left(\begin{smallmatrix}\bar\chi_7&\ast\\0&1\end{smallmatrix}\right)$ with $\ast$ tr\`es ramifi\'e, so $\rhobar_7|_{G_{F_{\cp7}}}$ has Serre weight $8$~\cite{Ser87} and admits a crystalline ordinary lift with Hodge--Tate weights $\{0,7\}$~\cite[Lemma~3.5]{KW09b}, which is potentially diagonalizable since $7$ is unramified in $F$.
\item At $\p_7$: the lift $\rho_{f_4,\iota_7}|_{G_{F_{\p_7}}}\otimes\chi_7^3\eta$, with $\eta$ unramified, has Hodge--Tate weights $\{3,4\}$ and is potentially diagonalizable, being a crystalline twist of a potentially Barsotti--Tate representation.
\end{itemize}
Following~\cite[\S3.2]{BD26}, consider the global deformation problem for $\rhobar_7$ with fixed determinant $\mu=\chi_7^7$ given by the following components of the local framed deformation rings: at $\p_7$ and at $\cp7$, the components of the potentially crystalline deformation rings containing the lifts above (nonempty, $\OO$-flat of relative dimension $4$ by~\cite[Cor.~3.3.3]{All19} and~\cite[\S3.2.7]{KW09b}); at the archimedean places, odd deformations (relative dimension $2$~\cite[Prop.~3.3]{KW09b}); at the other ramified places, inertia-finite or semistable deformations as appropriate (relative dimension $3$~\cite[\S\S3.3--3.4]{KW09b}). By~\cite[Prop.~3.5]{BD21} the completed tensor product of local rings is $\OO$-flat of relative dimension $3|S|$, and the argument of~\cite[\S3.3]{BD21} shows that the global deformation ring $R$ has dimension at least one. By~\cite[Thm.~1.1.1]{Eme+26}, $R$ is finite over $\OO$, so the deformation problem has a solution with values in $\Qbar_7$. Every such solution is modular by Theorem~\ref{thm:MLT-split}, since $7$ splits in $F$; it is attached to a newform $f_5$ of weight $(2,8)$ (see the description of Hodge--Tate weights in Section~\ref{sec:tools}). The congruence is safe by Proposition~\ref{prop:nonsolvable} (nonsolvability is invariant under twist) and Theorem~\ref{thm:BD}.
\end{proof}

\begin{lemma}\label{lem:Q2-4}
$f_5$ is safely connected to a newform $f_6\in S_{k'}(\p_7^2\q_\infty^2)$ of some even parallel weight $k'$.
\end{lemma}

\begin{proof}
Let $q$ be the residue characteristic of $\q$. The representations $\rhobar_{f_5,\iota_q}$ and then $\rhobar_{f_5',\iota_{\ell_\infty}}$ have nonsolvable image because of $\q_\infty$; taking crystalline lifts~\cite[Thm.~1.1]{DR18} we remove $\q$ and then $\ell_\infty$ from the level, obtaining $f_5'$ and $f_6$. Since $q$ and $\ell_\infty$ split in $F'$, both congruences are safe by Theorem~\ref{thm:MLT-split} and Proposition~\ref{prop:nonsolvable}.
\end{proof}

We now remove the good dihedral prime $\q_\infty$; from this point on, control of the residual images relies on the micro good dihedral prime $\p_7$.

\begin{lemma}\label{lem:Q2-5}
$f_6$ is safely congruent to a newform $f_7\in S_{k''}(\p_7^2)$ of some even parallel weight $k''$.
\end{lemma}

\begin{proof}
Let $q_\infty$ be the residue characteristic of $\q_\infty$ and $\rhobar:=\rhobar_{f_6,\iota_{q_\infty}}$. By construction $q_\infty$ splits in $F(\sqrt{-7})$, so $\left(\frac{-7}{q_\infty}\right)=1$; as $q_\infty\equiv1\pmod8$, quadratic reciprocity gives $\left(\frac{q_\infty}{7}\right)=1$, so $\p_7$ splits in $F(\sqrt{q_\infty})=\Fs$. By Corollary~\ref{cor:sc-notbad}, $\rhobar$ is irreducible and not bad dihedral, and~\cite[Thm.~1.1]{DR18} gives a crystalline modular lift, attached to $f_7$. For safeness we distinguish the possible projective images of $\rhobar$.
\begin{itemize}
\item Nonsolvable: Proposition~\ref{prop:nonsolvable} and Theorem~\ref{thm:MLT-split} (as $q_\infty$ splits in $F'$).
\item Dihedral, $\rhobar\simeq\Ind_K^F\alpha$ with $K\neq\Fs$: $K/F$ is ramified (class number one) only at primes above $q_\infty$ or at $\p_7$. In the first case $K$ is disjoint from $F'$, which is unramified above $q_\infty$; in the second, $K$ is the extension attached to $\psi_{\p_7}$, which is not totally real. We conclude by Corollary~\ref{cor:dihedral-safe}.
\item $A_4$: let $E$ be the field cut out by $\Pp\rhobar$ and $E'=E\cap F'$, a totally real Galois extension of $F$ ramified only at $\p_7$. If $E'\neq F$, there would be a totally real cyclic cubic extension of $F$ ramified only at $\p_7$, but the $3$-part of $\Cl_{\p_7}(\OO_F)$ is trivial (Lemma~\ref{lem:rayclass}). So $E'=F$, $\Pp\rhobar(G_{F'})\simeq A_4$ (Proposition~\ref{prop:disjoint}), $\rhobar|_{G_{F'}}$ is not bad dihedral (Lemma~\ref{lem:TW}), and Theorem~\ref{thm:MLT-split} applies.
\item $S_4$: as above, $\Gal(E\cap F'/F)$ is a quotient of $S_4$; if nontrivial it has a quotient of order $2$, giving a totally real quadratic extension ramified only at $\p_7$, which does not exist by Lemma~\ref{lem:characters}. So $E\cap F'=F$ and we conclude as before.\qedhere
\end{itemize}
\end{proof}

\begin{lemma}\label{lem:Q2-6}
$f_7$ is safely congruent, up to twist, modulo $31$ to a newform $f_8\in S_2(\p_7^2\p_{31}^{m_1}\cp{31}^{m_2},\omega_{31}^{k''-2})$ with $m_1,m_2\in\{0,1,2\}$, whose types at $\p_{31},\cp{31}$ are $(\omega_{31}^a\oplus\omega_{31}^b,0)$ or $(\omega_{31}^c\oplus\omega_{31}^c,N\neq0)$ with $a,b,c$ even. In particular the characters in these types and the nebentypus have odd order dividing $15$.
\end{lemma}

\begin{proof}
Since $k''$ is even, $\omega_{31}^{k''-2}$ has odd order dividing $15$, and it is unramified at $\p_7$. The prime $\p_7$ splits in $F(\sqrt{-31})=\Fs$, so $\rhobar_{31}:=\rhobar_{f_7,\iota_{31}}$ is irreducible and not bad dihedral (Corollary~\ref{cor:sc-notbad}). As $k''$ is uncontrolled, we cannot assume a Fontaine--Laffaille situation. The restriction of $\rhobar_{31}$ to $G_{F_{\p_{31}}}\simeq G_{\Q_{31}}$ is $\bar\chi_{31}^b\otimes\bar\rho$ with $\bar\rho$ of Serre weight $k_0\in\{2,4,\dots,32\}$ (even, since $\rhobar_{31}$ is odd). If $k_0\neq32$, $\bar\rho$ has a weight-$2$ lift of type $(\omega_{31}^{k_0-2}\oplus1,0)$, so $\rhobar_{31}|_{G_{F_{\p_{31}}}}$ has a lift of type $(\omega_{31}^{a}\oplus\omega_{31}^b,0)$ with $a=b+k_0-2$; as $a+b\equiv k''-2\pmod{30}$, $a$ and $b$ have the same parity, and twisting by $\psi_{\p_{31}}$ (which is $\omega_{31}^{15}$ on inertia) we may assume both even. If $k_0=32$, $\bar\rho$ has a Steinberg weight-$2$ lift and, after twisting, we get a type $(\omega_{31}^c\oplus\omega_{31}^c,N)$ with $c$ even. The same applies at $\cp{31}$, twisting by $\psi_{\cp{31}}$. Theorem~\ref{thm:BD}, with these lifts at the primes above $31$ and minimal lifts elsewhere, gives $f_8$.

Safeness is proved exactly as in Lemma~\ref{lem:Q2-5}, replacing $q_\infty$ by $31$: in the nonsolvable and solvable exceptional cases we use Theorem~\ref{thm:MLT-split} and the hypothesis that $31$ splits in $F'$; in the dihedral case the field $K$ is ramified only at $\p_7$ or at primes above $31$, and in the latter case it is disjoint from $F'$ because $F'/F$ is unramified above $31$.
\end{proof}

\begin{lemma}\label{lem:Q2-7}
$f_8$ is safely connected to a newform $g\in S_2(\p_7^2\p_{31}\cp{31})$ that is unramified supercuspidal at $\p_7$ of order $4$ and Steinberg at most at $\p_{31}$ and $\cp{31}$; that is, $g$ satisfies the hypotheses of Theorem~\ref{thm:examples}.
\end{lemma}

\begin{proof}
As in Lemma~\ref{lem:step0-d}, we remove the characters of order dividing $15$ by minimal lifts modulo $3$ and then modulo $5$; now there is no good dihedral prime, so the residual images must be analysed.

\emph{Modulo $3$.} $\p_7$ splits in $F(\sqrt{-3})$, so $\rhobar_3:=\rhobar_{f_8,\iota_3}$ is irreducible and not bad dihedral. A minimal lift (Theorem~\ref{thm:BD}) yields $f_9\in S_2(\p_7^2\p_{31}^{m_1'}\cp{31}^{m_2'},\varphi')$ whose characters at the primes above $31$ have order dividing $5$. Safeness: if the image is nonsolvable, use Proposition~\ref{prop:nonsolvable} and Theorem~\ref{thm:BD}. If $\rhobar_3\simeq\Ind_K^F\alpha$ with $K\ne F(\sqrt{-3})$, then $K/F$ is ramified only in $\{\p_7,\p_{31},\cp{31},\p_3\}$, where $\p_3$ is the prime above $3$; if it is ramified above $31$ it is disjoint from $F'$, and if it is ramified only in $\{\p_3,\p_7\}$ it is not totally real, by inspection of the complete list of quartic fields unramified outside $\{2,3,7\}$ in the LMFDB~\cite{LMFDB}; Corollary~\ref{cor:dihedral-safe} applies. If the projective image is $A_4$, a nontrivial $E\cap F'$ would yield a totally real cyclic cubic extension of $F$ ramified only in $\{\p_3,\p_7\}$ in which $31$ splits; inspection of the $20$ totally real sextic fields unramified outside $\{2,3,7\}$ containing $\Q(\sqrt2)$ shows that none exists. If it is $S_4$, a nontrivial $E\cap F'$ would yield a totally real quadratic extension ramified only in $\{\p_3,\p_7\}$, which we have just excluded.

\emph{Reduction to a split prime above $\p_7$.} Let $\mathfrak P_7$ be a prime of $F'$ above $\p_7$ and $\widetilde F\subseteq F'$ the fixed field of its decomposition group. Then $F'/\widetilde F$ is solvable, the prime of $\widetilde F$ below $\mathfrak P_7$ is split over $F$, and $31$ splits in the Galois closure of $\widetilde F/F$. Moreover $\sqrt5\notin\widetilde F$, since $7$ is inert in $\Q(\sqrt5)$ while $\widetilde F$ has a prime of degree one above $7$. By Remark~\ref{rem:solvable}, we may replace $F'$ by $\widetilde F$ (which need not be Galois over $F$).

\emph{Modulo $5$.} $\rhobar_5:=\rhobar_{f_9,\iota_5}$ is irreducible by the supercuspidal type at $\p_7$, but now $\p_7$ is inert in $F(\sqrt5)=\Fs$, so the bad dihedral case cannot be excluded a priori. If $\rhobar_5\simeq\Ind_{F(\sqrt5)}^F\varphi$, then $\rhobar_5|_{G_{\widetilde F}}$ is irreducible (Proposition~\ref{prop:localInd}) and, as $\sqrt5\notin\widetilde F$, isomorphic to $\Ind_{\widetilde F(\sqrt5)}^{\widetilde F}\varphi$; the modularity of the restriction then follows from~\cite[Thm.~1.2]{Tho16}. Otherwise, since $\det\rhobar_5=\bar\chi_5$, Theorem~\ref{thm:BD} applies even if the projective image is $\PSL_2(\F_5)$ (see the last sentence of Theorem~\ref{thm:BD}), and a minimal lift gives $g$, which has trivial nebentypus and is Steinberg at most above $31$. For safeness: the nonsolvable case is handled by Proposition~\ref{prop:nonsolvable} and Theorem~\ref{thm:BD}. If $\rhobar_5\simeq\Ind_K^F\alpha$ with $K\ne F(\sqrt5)$, $K$ is ramified only in $\{\p_5,\p_7,\p_{31},\cp{31}\}$; if it is ramified above $31$ it is disjoint from $\widetilde F$; otherwise the LMFDB list of quartic fields unramified outside $\{2,5,7\}$ shows that $K$ is $F(\sqrt5)$ (excluded) or one of two non-totally real extensions; we conclude as in Corollary~\ref{cor:dihedral-safe}, which only uses the split prime above $\p_7$. If the image is $A_4$, a nontrivial intersection with $\widetilde F$ would produce a totally real cyclic cubic extension of $F$ ramified only at $\{\p_5,\p_7\}$ in which $31$ splits; the $3$-part of $\Cl_{\p_5\p_7}(\OO_F)$ is $\Z/3$, the unique such extension has LMFDB label \texttt{12.12.6146560000000000.1}, and $31$ does not split in it. If the image is $S_4$, let $E$ be the field cut out by $\Pp\rhobar_5$, $E'=E\cap\widetilde F$ and $E'^N$ its Galois closure, which is totally real and ramified only at $\{\p_5,\p_7\}$. Then $\Gal(E/E'^N)$ is a normal subgroup of $S_4$: if it is $S_4$, then $E'=F$ and we conclude; if it is $A_4$, then $E'=F(\sqrt5)\subseteq\widetilde F$, which is impossible; if it is $V_4$ or trivial, $F$ would have a totally real $S_3$-extension ramified only at $\{\p_5,\p_7\}$, whose quadratic subfield must be $F(\sqrt5)$; but the $3$-part of $\Cl_{\tilde\p_5\tilde\p_7}$ of $\Q(\sqrt2,\sqrt5)$ is $\Z/3$, and the unique cubic extension (again \texttt{12.12.6146560000000000.1}) is cyclic of degree $6$ over $F$, not $S_3$. So safeness holds in all cases.
\end{proof}

\begin{proof}[Proof of Theorem~\ref{thm:Q2}]
Lemmas~\ref{lem:Q2-1}--\ref{lem:Q2-7} give a safe chain from $f$ to a newform $g$ satisfying the hypotheses of Theorem~\ref{thm:examples} for $\Q(\sqrt2)$, which satisfies base change to $F'$.
\end{proof}

\subsection{\texorpdfstring{$F=\Q(\sqrt{37})$}{F=Q(sqrt 37)}, $p=3$}\label{subsec:proofQ37}

\begin{theorem}\label{thm:Q37}
Let $f$ be a newform over $\Q(\sqrt{37})$ of odd level and trivial nebentypus, and let $F'/F$ be a totally real finite Galois extension in which $3$ splits completely. Then $f$ satisfies base change to $F'$.
\end{theorem}

\begin{proof}
Since $7$ splits in $F$, the proofs of Lemmas~\ref{lem:Q2-1}--\ref{lem:Q2-4} apply verbatim (using $\psi_{\p_7}$ from Lemma~\ref{lem:characters}) and give a safe chain up to twist from $f$ to a newform $f_6\in S_{k'}(\p_7^2\q_\infty^2)$ of even parallel weight $k'$, unramified supercuspidal of order $4$ at $\p_7$, with $\q_\infty$ a good dihedral prime.

\emph{Removing $\q_\infty$.} As in Lemma~\ref{lem:Q2-5}, $q_\infty$ splits in $\Q(\sqrt{-7})$ and $q_\infty\equiv1\pmod8$, so $\p_7$ splits in $\Fs$ and $\rhobar:=\rhobar_{f_6,\iota_{q_\infty}}$ is irreducible and not bad dihedral; a crystalline lift gives $f_7\in S_{k''}(\p_7^2)$. Safeness follows as in Lemma~\ref{lem:Q2-5}: in the dihedral case $K$ is ramified above $q_\infty$ or $K$ is the non-totally real extension attached to $\psi_{\p_7}$; in the $A_4$ case the $3$-part of $\Cl_{\p_7}(\OO_F)$ is trivial; in the $S_4$ case there is no totally real quadratic extension ramified only at $\p_7$.

\emph{Last step, modulo $3$.} $\p_7$ splits in $F(\sqrt{-3})$, so $\rhobar_3:=\rhobar_{f_7,\iota_3}$ is irreducible and not bad dihedral. Write $\rhobar_3|_{G_{F_{\p_3}}}=\bar\chi_3^a\otimes\bar\rho'$ with $\bar\rho'$ of Serre weight $2$ or $4$. In the first case $\bar\rho'$ has a crystalline weight-$2$ lift and, twisting by $\psi_{\p_3}$ (which is $\omega_3$ on inertia), $\rhobar_3|_{G_{F_{\p_3}}}$ has a crystalline weight-$2$ lift; in the second, it has a lift of type $(1\oplus1,N\neq0)$ after twisting. The same holds at $\cp3$ with $\psi_{\cp3}$. Theorem~\ref{thm:BD} gives, up to twist, $g\in S_2(\p_7^2\p_3\cp3)$, unramified supercuspidal of order $4$ at $\p_7$ and Steinberg at most above $3$. For safeness: in the nonsolvable case use Theorem~\ref{thm:MLT-split}, since $3$ splits in $F'$; in the dihedral case $K\ne F(\sqrt{-3})$ is ramified in $\{\p_7,\p_3,\cp3\}$, and it is disjoint from $F'$ if ramified above $3$ (as $3$ splits in $F'$), and not totally real if ramified only at $\p_7$; in the $A_4$ and $S_4$ cases $E\cap F'$ is a totally real Galois extension ramified only at $\p_7$, which is trivial as before. By Theorem~\ref{thm:examples}, $g$ satisfies base change to $F'$.
\end{proof}

\subsection{\texorpdfstring{$F=\Q(\sqrt{61})$}{F=Q(sqrt 61)}, $p=3$}\label{subsec:proofQ61}

\begin{theorem}\label{thm:Q61}
Let $f$ be a newform over $\Q(\sqrt{61})$ of odd level and trivial nebentypus, and let $F'/F$ be a totally real finite Galois extension in which $3$ splits completely. Then $f$ satisfies base change to $F'$.
\end{theorem}

\begin{proof}
\emph{Weight $6$.} By Corollary~\ref{cor:rayuela} we reach $f_1\in S_2(\q^2\ell_\infty\q_\infty^2)$, and~\cite[Thm.~4.5]{DR18} at $3$ gives $f_2\in S_6(\q^2\ell_\infty\q_\infty^2)$; safe by Theorem~\ref{thm:BD}.

\emph{The micro good dihedral prime $\p_{13}$.} The representation $\rhobar_{13}:=\rhobar_{f_2,\iota_{13}}$ has nonsolvable image. We apply Theorem~\ref{thm:BD} with determinant $\chi_{13}\omega_{13}^4$, a supercuspidal lift at $\p_{13}$ induced by a character of order $21$ on inertia~\cite[proof of Prop.~3.9]{BD26}, the lift of type $(\omega_{13}^4\oplus1,0)$ at $\cp{13}$ and minimal lifts elsewhere, obtaining $f_3\in S_2(\p_{13}^2\cp{13}\q^2\ell_\infty\q_\infty^2,\omega_{13}^4)$ with nebentypus of order $3$. The congruence is safe by Theorem~\ref{thm:BLGGT}, since $\rho_{f_2}$ is crystalline in the Fontaine--Laffaille range above $13$ (unramified in $F$) and $\rho_{f_3}$ is potentially Barsotti--Tate there. A minimal lift modulo $3$ (Theorem~\ref{thm:BD}, nonsolvable image) gives $f_4\in S_2(\p_{13}^2\cp{13}\q^2\ell_\infty\q_\infty^2)$, unramified supercuspidal of order $7$ at $\p_{13}$ and Steinberg at most at $\cp{13}$.

\emph{Removing $\cp{13}$, $\q$, $\ell_\infty$.} As in Lemma~\ref{lem:Q2-3}, twisting by $\psi_{\p_{13}}$ (which is $\omega_{13}^6$ on inertia), we obtain a safe congruence up to twist with $f_5\in S_{k^\star}(\p_{13}^2\q^2\ell_\infty\q_\infty^2)$, $k^\star\in\{(2,2),(2,14)\}$; and as in Lemma~\ref{lem:Q2-4}, a safe chain to $f_6\in S_{k'}(\p_{13}^2\q_\infty^2)$.

\emph{Removing $\q_\infty$.} $q_\infty$ splits in $\Q(\sqrt{13})$, so $\left(\frac{13}{q_\infty}\right)=1$, hence $\left(\frac{q_\infty}{13}\right)=1$ and $\p_{13}$ splits in $\Fs=F(\sqrt{q_\infty})$; $\rhobar:=\rhobar_{f_6,\iota_{q_\infty}}$ is irreducible and not bad dihedral, and a crystalline lift gives $f_7\in S_{k''}(\p_{13}^2)$. For safeness: $A_4$ and $S_4$ are excluded since they have no element of order $7$ (Proposition~\ref{prop:order}); in the dihedral case $K\ne\Fs$ is ramified above $q_\infty$ (hence disjoint from $F'$) or only at $\p_{13}$. In the latter case, $K$ is the unique such extension $K_0$, attached to $\psi_{\p_{13}}$ (the $2$-part of $\Cl_{\p_{13}\infty_1\infty_2}(\OO_F)\simeq\Z/12$ is $\Z/4$). The field $K_0$ is totally real, but the primes above $3$ are inert in $K_0$; since they split in $F'$, $K_0$ is disjoint from $F'$. We conclude by Corollary~\ref{cor:dihedral-safe}.

\emph{Last step, modulo $3$.} $\p_{13}$ splits in $F(\sqrt{-3})$, and $\psi_{\p_3},\psi_{\cp3}$ are $\omega_3$ on inertia; the argument of the last step of Theorem~\ref{thm:Q37} gives, up to twist, $g\in S_2(\p_{13}^2\p_3\cp3)$ with the types of Theorem~\ref{thm:examples}. For safeness, the exceptional cases are excluded by the element of order $7$; in the dihedral case $K\ne F(\sqrt{-3})$ is ramified above $3$ (disjoint from $F'$) or equal to $K_0$ (disjoint from $F'$ as above). By Theorem~\ref{thm:examples}, $g$ satisfies base change to $F'$.
\end{proof}

\subsection{\texorpdfstring{$F=\Q(\sqrt{13})$}{F=Q(sqrt 13)}, $p=3$}\label{subsec:proofQ13}

\begin{theorem}\label{thm:Q13}
Let $f$ be a newform over $\Q(\sqrt{13})$ of odd level and trivial nebentypus, and let $F'/F$ be a totally real finite Galois extension in which $3$ splits completely. Then $f$ satisfies base change to $F'$.
\end{theorem}

\begin{proof}
\emph{Weight $4$.} As in Lemma~\ref{lem:Q2-1}, $f$ is safely connected to $f_2\in S_4(\q^2\ell_\infty\q_\infty^2)$.

\emph{The micro good dihedral prime $\p_{43}$.} Applying Theorem~\ref{thm:BD} to $\rhobar_{43}:=\rhobar_{f_2,\iota_{43}}$ (nonsolvable image), with a supercuspidal lift at $\p_{43}$ induced by a character of order $231=3\cdot7\cdot11$ on inertia~\cite[proof of Prop.~3.9]{BD26}, the lift of type $(\omega_{43}^2\oplus1,0)$ at $\cp{43}$ (Fontaine--Laffaille range, $43$ split in $F$) and minimal lifts elsewhere, we obtain $f_3\in S_2(\p_{43}^2\cp{43}\q^2\ell_\infty\q_\infty^2,\omega_{43}^2)$, with nebentypus of order $21$. Safeness follows from Theorem~\ref{thm:BLGGT} as in Lemma~\ref{lem:Q2-2}. Minimal lifts modulo $3$ and then modulo $7$ (nonsolvable images because of $\q_\infty$) give $f_4\in S_2(\p_{43}^2\cp{43}\q^2\ell_\infty\q_\infty^2)$, unramified supercuspidal of order $11$ at $\p_{43}$ and Steinberg at most at $\cp{43}$.

\emph{Removing $\cp{43}$, $\q$, $\ell_\infty$.} Twisting by $\psi_{\p_{43}}$ (equal to $\omega_{43}^{21}$ on inertia) and arguing as in Lemma~\ref{lem:Q2-3}, we reach $f_5\in S_{k^\star}(\p_{43}^2\q^2\ell_\infty\q_\infty^2)$, $k^\star\in\{(2,2),(2,44)\}$; then, as in Lemma~\ref{lem:Q2-4}, $f_6\in S_{k'}(\p_{43}^2\q_\infty^2)$.

\emph{Removing $\q_\infty$.} $q_\infty$ splits in $\Q(\sqrt{-43})$ and $q_\infty\equiv1\pmod8$, so $\left(\frac{q_\infty}{43}\right)=1$ and $\p_{43}$ splits in $\Fs$; a crystalline lift gives $f_7\in S_{k''}(\p_{43}^2)$. Exceptional images are excluded by an element of order $11$; in the dihedral case $K$ is ramified above $q_\infty$ (disjoint from $F'$) or only at $\p_{43}$ (not totally real, Lemma~\ref{lem:characters}).

\emph{Last step, modulo $3$.} $\p_{43}$ splits in $F(\sqrt{-3})$; twisting by $\psi_{\p_3},\psi_{\cp3}$ as in Theorem~\ref{thm:Q37}, we obtain $g\in S_2(\p_{43}^2\p_3\cp3)$ with the types of Theorem~\ref{thm:examples}. Safeness: nonsolvable case by Theorem~\ref{thm:MLT-split} ($3$ splits in $F'$); exceptional cases excluded by the element of order $11$; in the dihedral case $K\ne F(\sqrt{-3})$ is ramified above $3$ (disjoint from $F'$) or only at $\p_{43}$ (not totally real).
\end{proof}

\subsection{\texorpdfstring{$F=\Q(\sqrt5)$}{F=Q(sqrt 5)}, $p=11$}\label{subsec:proofQ5}

\begin{theorem}\label{thm:Q5}
Let $f$ be a newform over $\Q(\sqrt5)$ of odd level and trivial nebentypus, and let $F'/F$ be a totally real finite Galois extension in which $11$ splits completely. Then $f$ satisfies base change to $F'$.
\end{theorem}

\begin{proof}
\emph{Weight $6$ and the micro good dihedral prime $\p_{31}$.} As for $\Q(\sqrt{61})$ we reach $f_2\in S_6(\q^2\ell_\infty\q_\infty^2)$. Applying Theorem~\ref{thm:BD} to $\rhobar_{f_2,\iota_{31}}$ with determinant $\chi_{31}\omega_{31}^4$, a supercuspidal lift at $\p_{31}$ induced by a character of order $480=3\cdot5\cdot32$ on inertia, the lift of type $(\omega_{31}^4\oplus1,0)$ at $\cp{31}$ and minimal lifts elsewhere, we get $f_3\in S_2(\p_{31}^2\cp{31}\q^2\ell_\infty\q_\infty^2,\omega_{31}^4)$, safely by Theorem~\ref{thm:BLGGT}. Minimal lifts modulo $3$ and modulo $5$ give $f_4\in S_2(\p_{31}^2\cp{31}\q^2\ell_\infty\q_\infty^2)$, unramified supercuspidal of order $32$ at $\p_{31}$ and Steinberg at most at $\cp{31}$. For any newform with this type at $\p_{31}$ and any odd $p'\ne31$, $\rho|_{I_{\p_{31}}}=\psi\oplus\psi^{31}$ with $\psi$ of order $32$, so by Proposition~\ref{prop:order} the projective image contains an element of order $16$ (the order of $\xi^{-30}$ for $\xi$ of order $32$). In particular $A_4$, $S_4$ and $\PSL_2(\F_5)$ never occur as projective images below.

\emph{Removing $\cp{31}$, $\q$, $\ell_\infty$, $\q_\infty$.} Twisting by $\psi_{\p_{31}}$ and arguing as in Lemma~\ref{lem:Q2-3} gives $f_5$ of weight $(2,2)$ or $(2,32)$; Lemma~\ref{lem:Q2-4} gives $f_6\in S_{k'}(\p_{31}^2\q_\infty^2)$. Since $q_\infty$ splits in $\Q(\sqrt{-31})$ and $q_\infty\equiv1\pmod8$, $\p_{31}$ splits in $\Fs$; a crystalline lift gives $f_7\in S_{k''}(\p_{31}^2)$, and safeness follows as before (in the dihedral case $K$ is ramified above $q_\infty$, or only at $\p_{31}$ and then not totally real).

\emph{Modulo $11$.} The prime $\p_{31}$ splits in $F(\sqrt{-11})$, so $\rhobar_{11}:=\rhobar_{f_7,\iota_{11}}$ is irreducible and not bad dihedral. As in Lemma~\ref{lem:Q2-6} (with Serre weights in $\{2,4,\dots,12\}$, congruences modulo $10$ and the characters $\psi_{\p_{11}},\psi_{\cp{11}}$, equal to $\omega_{11}^5$ on inertia), Theorem~\ref{thm:BD} gives, up to twist, $f_8\in S_2(\p_{31}^2\p_{11}^{m_1}\cp{11}^{m_2},\omega_{11}^{k''-2})$, with characters of odd order dividing $5$ at the primes above $11$. Safeness: nonsolvable case by Theorem~\ref{thm:MLT-split}, since $11$ splits in $F'$; in the dihedral case $K\ne F(\sqrt{-11})$ is ramified above $11$ (disjoint from $F'$) or only at $\p_{31}$ (not totally real).

\emph{Modulo $5$.} Here $\Fs=F(\zeta_5)$, since $\sqrt5\in F$. The prime $\p_{31}$ splits in $F(\zeta_5)$, so $\rhobar_5:=\rhobar_{f_8,\iota_5}$ is irreducible and not bad dihedral, and its projective image is not $\PSL_2(\F_5)$. Modulo $5$ the characters of order dividing $5$ disappear, and a minimal lift gives $g\in S_2(\p_{31}^2\p_{11}\cp{11})$ with trivial nebentypus and the types of Theorem~\ref{thm:examples}. Safeness: nonsolvable case by Theorem~\ref{thm:BD}; in the dihedral case $K\neq\Fs$ is ramified in $\{\p_{31},\p_5,\p_{11},\cp{11}\}$; if ramified above $11$ it is disjoint from $F'$, and otherwise it is not totally real, since the $2$-part of $\Cl_{\p_5\p_{31}}(\OO_F)$ is trivial; Corollary~\ref{cor:dihedral-safe} applies. By Theorem~\ref{thm:examples}, $g$ satisfies base change to $F'$.
\end{proof}

This completes the proof of Theorem~\ref{thm:main}.
\section{Last-minute addendum: removing the splitting hypothesis}\label{sec:addendum}

While this paper was being completed, two new modularity lifting theorems became available~\cite{Die-facet,DF-ALT}. They play the role of the Kisin-type Theorem~\ref{thm:MLT-split}, but impose no condition on the behaviour of $p$ in the base field. In this section we explain how they allow us to remove the hypothesis that $p$ splits completely in $F'$ in Theorem~\ref{thm:main}.

\begin{thmx}[{\cite[Thm.~1.2 and Thm.~9.1]{Die-facet}}]\label{thm:facet}
Let $p\ge7$ and let $F$ be a totally real field, in which $p$ may ramify. Let $\rho\colon G_F\to\GL_2(\Qbar_p)$ be continuous, unramified outside finitely many places, and potentially semistable with distinct Hodge--Tate weights at every $v\mid p$. Assume that $\rho$ is potentially modular, that $\rhobar$ is modular, and that $\rhobar|_{G_{F(\zeta_p)}}$ is absolutely irreducible with non-dihedral projective image (an image isomorphic to the Klein four-group counts as dihedral). Then $\rho$ is modular.
\end{thmx}

\begin{thmx}[{\cite{DF-ALT}}]\label{thm:DF}
Let $p$ be an odd prime and $F$ a totally real field. Let $\rho\colon G_F\to\GL_2(\Qbar_p)$ be a regular de Rham representation, unramified outside finitely many places, such that $\rhobar$ is modular and $\rhobar(G_{F(\zeta_p)})$ is adequate. Then $\rho$ is modular.
\end{thmx}

\begin{remark}\label{rem:adequate}
For $p\ge7>2(n+1)$ with $n=2$, every finite subgroup of $\GL_2(\Fbar_p)$ acting absolutely irreducibly is adequate~\cite[Appendix]{Tho12}. Hence, for $p\ge7$, Theorem~\ref{thm:DF} applies as soon as $\rhobar|_{G_{F(\zeta_p)}}$ is absolutely irreducible, and in particular it also covers the residually dihedral case excluded in Theorem~\ref{thm:facet}. For $p=3$ adequacy is a genuine condition; on the other hand, an absolutely irreducible subgroup of $\GL_2(\Fbar_p)$ of order prime to $p$ is always adequate (see~\cite[Lemma~2.11]{ADP} and~\cite{Tho12}).
\end{remark}

\begin{theorem}\label{thm:nosplit}
Let $F$ be one of $\Q(\sqrt2)$, $\Q(\sqrt5)$, $\Q(\sqrt{13})$, $\Q(\sqrt{61})$ and let $F'/F$ be any totally real finite Galois extension. Then every Hilbert newform over $F$ with odd level and trivial nebentypus satisfies base change to $F'$.
\end{theorem}

\begin{proof}
We first treat $\Q(\sqrt2)$ and $\Q(\sqrt5)$; the changes for $\Q(\sqrt{13})$ and $\Q(\sqrt{61})$ are explained in Remark~\ref{rem:p3}. We go through the proof of Theorem~\ref{thm:main} and locate the uses of the hypothesis that $p_F$ ($=31$ for $\Q(\sqrt2)$, $11$ for $\Q(\sqrt5)$) splits in $F'$. All the other auxiliary primes of Sections~\ref{sec:rayuela} and~\ref{sec:proof} ($p_0$, $\ell_i$, $t_i$, $q_i$, $\ell_\infty$, $q_\infty$) are chosen by Chebotarev to split in $F'$, which is possible for every $F'$; the steps in which the micro good dihedral prime is introduced use Theorems~\ref{thm:BD} and~\ref{thm:BLGGT}, which impose nothing on $F'$ (Lemma~\ref{lem:Q2-3} and its analogue only use that the relevant prime splits in $F$); and Theorem~\ref{thm:examples} holds for every $F'$. The hypothesis on $p_F$ is used in two ways:
\begin{enumerate}[label=(\alph*)]
\item\label{use:MLT} to apply Theorem~\ref{thm:MLT-split} in residual characteristic $p_F$ to $\rho_{f_7}|_{G_{F'}}$, where $f_7\in S_{k''}(\q^2)$ has uncontrolled weight (Lemma~\ref{lem:Q2-6} and the step modulo $11$ for $\Q(\sqrt5)$);
\item\label{use:image} to control the image of $\rhobar|_{G_{F'}}$ in the dihedral and exceptional cases, through the fact that $F'/F$ is unramified at the primes above $p_F$ (Lemmas~\ref{lem:Q2-6} and~\ref{lem:Q2-7} and the steps modulo $11$ and $5$ for $\Q(\sqrt5)$).
\end{enumerate}

\emph{Uses of type~\ref{use:image}.} Let $\q$ be the supercuspidal prime of Table~\ref{tab:data}. Every newform appearing after $f_4$ in the chains of Section~\ref{sec:proof} is unramified supercuspidal at $\q$, induced from a character of order $t\ge4$ on inertia. Let $\widetilde F\subseteq F'$ be the fixed field of the decomposition group of a prime of $F'$ above $\q$. Then $F'/\widetilde F$ is solvable, so by Remark~\ref{rem:solvable} it suffices to prove safeness with respect to $\widetilde F$, and $\widetilde F$ has a prime above $\q$ that is split over $F$. For every residual characteristic $\ell$ used in the steps listed in~\ref{use:image}, the prime $\q$ splits in $\Fs=F(\sqrt{\ell^\ast})$ (this was checked in each step), with the single exception of $\ell=5$ for $\Q(\sqrt2)$. By Proposition~\ref{prop:localInd}, $\rhobar|_{G_{\widetilde F}}$ is then irreducible and not bad dihedral, independently of the ramification of $F'$ above $p_F$. This replaces all the case-by-case arguments on dihedral and exceptional images in~\ref{use:image}: in the weight-$2$ steps we conclude with Theorem~\ref{thm:BD}. In the exceptional case ($\ell=5$, $F=\Q(\sqrt2)$) the proof of Lemma~\ref{lem:Q2-7} already works over $\widetilde F$: if $\rhobar_5|_{G_{\widetilde F}}$ is bad dihedral we apply~\cite[Thm.~1.2]{Tho16} as there, and otherwise Theorem~\ref{thm:BD}.

\emph{Uses of type~\ref{use:MLT}.} We must show that modularity of $\rho_g|_{G_{\widetilde F}}$ implies modularity of $\rho:=\rho_{f_7,\iota}|_{G_{\widetilde F}}$, where $\iota$ lies above $p_F\in\{31,11\}$. The representation $\rho$ is crystalline above $p_F$ with distinct Hodge--Tate weights, because the level $\q^2$ of $f_7$ is prime to $p_F$. Its reduction is modular, being isomorphic to $\rhobar_g|_{G_{\widetilde F}}$, and it is irreducible and not bad dihedral by the previous paragraph, so $\rhobar|_{G_{\widetilde F(\zeta_{p_F})}}$ is absolutely irreducible. If its projective image is not dihedral, we apply Theorem~\ref{thm:facet}; the hypothesis of potential modularity holds because $\rho$ is a member of the restriction to $G_{\widetilde F}$ of the compatible system attached to $f_7$, which is regular, odd and irreducible, hence potentially modular by the potential automorphy theorems of~\cite{BLGGT14} (cf.~\cite[Remark~1.3(a)]{Die-facet}). If the projective image is dihedral, we apply Theorem~\ref{thm:DF}, whose adequacy hypothesis holds by Remark~\ref{rem:adequate} since $p_F\ge7$.
\end{proof}

\begin{remark}[The case $p_F=3$]\label{rem:p3}
For $F=\Q(\sqrt{13})$, $\Q(\sqrt{37})$ and $\Q(\sqrt{61})$ we have $p_F=3$, and Theorem~\ref{thm:facet} is not available. The proof above goes through verbatim, with Theorem~\ref{thm:DF} in place of Theorem~\ref{thm:MLT-split} in the step modulo~$3$ from $f_7$ to $g$ (and the argument with $\widetilde F$ in place of the case-by-case analysis in the removal of $\q_\infty$ for $\Q(\sqrt{61})$ and in the last steps), provided $G:=\rhobar_{f_7,\iota_3}(G_{\widetilde F(\zeta_3)})$ is adequate. We know that $G$ is absolutely irreducible, and its projective image contains, by Proposition~\ref{prop:order}, the image of the local representation at $\q$:
\begin{itemize}
\item For $\Q(\sqrt{13})$ and $\Q(\sqrt{61})$ the projective image of $G$ contains an element of order $11$, respectively $7$ (an element of odd order lies in the index $\le2$ subgroup $\Pp\rhobar(G_{\widetilde F(\zeta_3)})$). This excludes the projective images $A_4$, $S_4$, $A_5$, $\PSL_2(\F_3)$, $\PGL_2(\F_3)$. If the projective image is dihedral, it has order prime to $3$ (Dickson's theorem), hence so does $G$, and $G$ is adequate by Remark~\ref{rem:adequate}. Otherwise $G$ contains $\SL_2(\F_{3^r})$ as a normal subgroup of index prime to $3$~\cite[Prop.~2.12]{ADP}, with $3^r\equiv\pm1$ modulo $11$, respectively $7$, so $r\ge5$, respectively $r\ge3$; by~\cite[Thm.~1.5 and Remark~1.6(3)]{Gur15}, the natural representation of $\SL_2(\F_{3^r})$ on $\Fbar_3^2$ is adequate for every $r\ge2$ (here $a=1<p-1=2$), and adequacy passes to subgroups of $\GL_2(\Fbar_3)$ normalizing $\SL_2(\F_{3^r})$, such as $G$. Hence $G$ is adequate in all cases, Theorem~\ref{thm:DF} applies, and Theorem~\ref{thm:nosplit} holds for $\Q(\sqrt{13})$ and $\Q(\sqrt{61})$.
\item For $\Q(\sqrt{37})$ the local character has order $4$, which only gives an element of order $2$ in the projective image. The dihedral case of order prime to $3$ is handled as above, but the cases in which the projective image of $G$ is $\PSL_2(\F_3)\simeq A_4$ or $\PGL_2(\F_3)\simeq S_4$ are not covered by the argument above (the dihedral and big image cases are handled as for the other two fields). So for $\Q(\sqrt{37})$ we obtain base change to every totally real finite Galois $F'/F$ only under the additional assumption that these two residual images do not occur in the step modulo~$3$.
\end{itemize}
\end{remark}
\appendix
\section{Candidate orbits}\label{app:orbits}

We record, for each field, the Galois orbits of the four spaces of Theorem~\ref{thm:examples} that pass Test~\ref{test:sc}, together with intrinsic characterizations that do not depend on \textsc{Magma}'s numbering, which we keep for reference. The complete decompositions (degrees of all orbits and outcomes of each part of the test) are in the repository \url{https://github.com/jgrmath/GL2-BaseChange}. Traces and norms of Hecke eigenvalues are taken in $K_f/\Q$; for a rational prime $r$ that is inert or ramified in $F$, $\p_r$ denotes the unique prime above $r$. In the column ``twist'', $[x_j]$ means that $f\otimes\psi_\q\in[x_j]$, and ``inner'' means $f\otimes\psi_\q\in[f]$. ``$W_\q$'' is the Atkin--Lehner eigenvalue at~$\q$.

\subsection{\texorpdfstring{$F=\Q(\sqrt{13})$}{F=Q(sqrt 13)}, $\q=\p_{43}$, $t=11$}\label{app:Q13}
Here $\left(\frac{-1}{43}\right)=-1$, so supercuspidal forms keep their $W_\q$ under twisting. The spaces have $12$, $29$, $30$ and $69$ Galois orbits respectively.

\smallskip\noindent\begin{tabular}{@{}lrlrl@{}}
\toprule
orbit & $\dim$ & twist & $W_\q$ & characterization\\
\midrule
\multicolumn{5}{@{}l}{$S_2(\p_{43}^2)^\new$}\\
$[f_8]$ & 15 & $[f_9]$ & $-1$ & dimension $15$, $\Nm(a_{\p_2})=43$\\
$[f_9]$ & 15 & $[f_8]$ & $-1$ & dimension $15$, $\Nm(a_{\p_2})=-43$\\
$[f_{12}]$ & 40 & inner & $+1$ & the only orbit of dimension $40$\\
\multicolumn{5}{@{}l}{$S_2(\p_3\p_{43}^2)^\new$}\\
$[g_{20}]$ & 15 & $[g_{21}]$ & $-1$ & dimension $15$, $\Nm(a_{\p_2})=1$\\
$[g_{21}]$ & 15 & $[g_{20}]$ & $-1$ & dimension $15$, $\Nm(a_{\p_2})=-1$\\
$[g_{22}]$ & 20 & inner & $+1$ & the only orbit of dimension $20$\\
$[g_{27}]$ & 25 & $[g_{28}]$ & $-1$ & dimension $25$, $\Nm(a_{\p_2})=23407$\\
$[g_{28}]$ & 25 & $[g_{27}]$ & $-1$ & dimension $25$, $\Nm(a_{\p_2})=-23407$\\
$[g_{29}]$ & 40 & inner & $+1$ & the only orbit of dimension $40$\\
\multicolumn{5}{@{}l}{$S_2(\cp3\p_{43}^2)^\new$}\\
$[h_{23}],[h_{26}]$ & 20 & each other & $-1$ & dimension $20$, $\Tr(a_{\p_2})=+1$, resp.\ $-1$\\
$[h_{24}],[h_{25}]$ & 20 & each other & $-1$ & dimension $20$, $\Tr(a_{\p_2})=+9$, resp.\ $-9$\\
$[h_{27}],[h_{30}]$ & 30 & each other & $+1$ & dimension $30$, $\Tr(a_{\p_2})=+10$, resp.\ $-10$\\
\multicolumn{5}{@{}l}{$S_2(\p_3\cp3\p_{43}^2)^\new$}\\
$[v_{38}],[v_{39}]$ & 5 & each other & $-1$ & dimension $5$, $\Tr(a_{\p_2})=-1$, resp.\ $+1$\\
$[v_{40}],[v_{41}]$ & 5 & each other & $-1$ & dimension $5$, $\Tr(a_{\p_2})=+7$, resp.\ $-7$\\
$[v_{46}],[v_{47}]$ & 10 & each other & $-1$ & dimension $10$, $\Tr(a_{\p_5})=+15$, resp.\ $-15$\\
$[v_{48}],[v_{49}]$ & 10 & each other & $-1$ & dimension $10$, $\Tr(a_{\p_5})=+22$, resp.\ $-22$\\
$[v_{51}]$ & 15 & $[v_{54}]$ & $-1$ & dim.\ $15$, $\Q(\zeta_{11})^+\subseteq K_f$, $\Tr(a_{\p_2})=+6$\\
$[v_{53}]$ & 15 & $[v_{57}]$ & $-1$ & dim.\ $15$, $\Q(\zeta_{11})^+\subseteq K_f$, $\Tr(a_{\p_2})=-6$\\
$[v_{54}]$ & 15 & $[v_{51}]$ & $-1$ & dim.\ $15$, $\Q(\zeta_{11})^+\subseteq K_f$, $\Tr(a_{\p_2})=+14$\\
$[v_{57}]$ & 15 & $[v_{53}]$ & $-1$ & dim.\ $15$, $\Q(\zeta_{11})^+\subseteq K_f$, $\Tr(a_{\p_2})=-14$\\
$[v_{66}],[v_{67}]$ & 40 & each other & $+1$ & dimension $40$, $\Tr(a_{\p_2})=-18$, resp.\ $+18$\\
$[v_{68}],[v_{69}]$ & 40 & each other & $+1$ & dimension $40$, $\Tr(a_{\p_2})=+2$, resp.\ $-2$\\
\bottomrule
\end{tabular}

\smallskip
\noindent Auxiliary orbits in $S_2(\cp3\p_{43}^2)^\new$: $[h_1]$ is the orbit of dimension one with $a_{\p_7}(h_1)=+7$; $[h_{13}]$ is the only orbit with coefficient field $\Q(\sqrt{17})$.

\subsection{\texorpdfstring{$F=\Q(\sqrt{37})$}{F=Q(sqrt 37)}, $\q=\p_7$, $t=4$}\label{app:Q37}
Here $\left(\frac{-1}{7}\right)=-1$. The spaces have $6$, $14$, $14$ and $27$ orbits.

\smallskip\noindent\begin{tabular}{@{}lrlrl@{}}
\toprule
orbit & $\dim$ & twist & $W_\q$ & characterization\\
\midrule
\multicolumn{5}{@{}l}{$S_2(\p_7^2)^\new$}\\
$[f_4]$ & 2 & inner & $-1$ & the only orbit of dimension $2$ with an inner twist by $\psi_{\p_7}$\\
$[f_6]$ & 6 & inner & $+1$ & the only orbit of dimension $6$\\
\multicolumn{5}{@{}l}{$S_2(\p_3\p_7^2)^\new$}\\
$[g_2],[g_4]$ & 1 & each other & $-1$ & $a_{\p_{13}}=-16$, resp.\ $+16$\\
$[g_7]$ & 2 & inner & $-1$ & dimension $2$, $\Tr(a_{\p_{23}})=-28$\\
$[g_8]$ & 2 & inner & $+1$ & dim.\ $2$, $\Tr(a_{\p_{23}})=+4$, $K_f=\Q(\sqrt2)$ (LMFDB \texttt{147.4-g})\\
$[g_9]$ & 2 & inner & $-1$ & dimension $2$, $\Tr(a_{\p_{23}})=+36$\\
$[g_{14}]$ & 6 & inner & $+1$ & the only orbit of dimension $6$\\
\multicolumn{5}{@{}l}{$S_2(\cp3\p_7^2)^\new$}\\
$[h_8],[h_{10}]$ & 3 & each other & $-1$ & dimension $3$, $\Tr(a_{\p_5})=+13$, resp.\ $-13$\\
$[h_{11}],[h_{12}]$ & 4 & each other & $+1$ & dimension $4$, $\Tr(a_{\p_5})=+22$, resp.\ $-22$\\
\multicolumn{5}{@{}l}{$S_2(\p_3\cp3\p_7^2)^\new$}\\
$[v_7],[v_{10}]$ & 1 & each other & $-1$ & $a_{\p_{17}}=+28$, resp.\ $-28$\\
$[v_8],[v_{11}]$ & 1 & each other & $+1$ & $a_{\p_{17}}=-3$, resp.\ $+3$\\
$[v_{20}],[v_{21}]$ & 3 & each other & $-1$ & dimension $3$, $\Tr(a_{\p_5})=+8$, resp.\ $-8$\\
$[v_{22}],[v_{23}]$ & 4 & each other & $+1$ & dimension $4$, $\Tr(a_{\p_5})=-4$, resp.\ $+4$\\
$[v_{26}],[v_{27}]$ & 8 & each other & $+1$ & dimension $8$, $\Tr(a_{\p_5})=+12$, resp.\ $-12$\\
\bottomrule
\end{tabular}

\subsection{\texorpdfstring{$F=\Q(\sqrt5)$}{F=Q(sqrt 5)}, $\q=\p_{31}$, $t=32$}\label{app:Q5}
Here $\left(\frac{-1}{31}\right)=-1$. The spaces have $6$, $28$, $27$ and $70$ orbits.

\smallskip\noindent\begin{tabular}{@{}lrlrl@{}}
\toprule
orbit & $\dim$ & twist & $W_\q$ & characterization\\
\midrule
$[f_6]$ & 8 & inner & $+1$ & the only orbit of $S_2(\p_{31}^2)^\new$ of dimension $8$\\
$[g_{25}],[g_{28}]$ & 16 & each other & $+1$ & dim.\ $16$, $\Q(\zeta_{32})^+\subseteq K_f$, $\Tr(a_{\p_3})=+16$, resp.\ $-16$\\
$[h_{21}]$ & 8 & inner & $+1$ & dimension $8$ with $K_f=\Q(\zeta_{32})^+$\\
$[h_{27}]$ & 24 & inner & $+1$ & the only orbit of $S_2(\cp{11}\p_{31}^2)^\new$ of dimension $24$\\
$[v_{67}],[v_{70}]$ & 104 & each other & $+1$ & dimension $104$, $\Tr(a_{\p_{13}})=+200$, resp.\ $-200$\\
$[v_{68}],[v_{69}]$ & 104 & each other & $+1$ & dimension $104$, $\Tr(a_{\p_{13}})=+120$, resp.\ $-120$\\
\bottomrule
\end{tabular}

\smallskip
\noindent Auxiliary orbit: $[g_2]$ is the orbit of dimension one of $S_2(\p_{11}\p_{31}^2)^\new$ with $a_{\p_{13}}(g_2)=+17$.

\subsection{\texorpdfstring{$F=\Q(\sqrt2)$}{F=Q(sqrt 2)}, $\q=\p_7$, $t=4$}\label{app:Q2}
The spaces have $1$, $12$, $18$ and $36$ orbits.

\smallskip\noindent\begin{tabular}{@{}lrlrl@{}}
\toprule
orbit & $\dim$ & twist & $W_\q$ & characterization\\
\midrule
$[f_1]$ & 2 & inner & $+1$ & the only orbit of $S_2(\p_7^2)^\new$\\
$[g_3]$ & 2 & inner & $-1$ & dimension $2$, $\Nm(a_{\p_2})=0$\\
$[g_4]$ & 2 & inner & $-1$ & dimension $2$, $\Nm(a_{\p_2})=-2$\\
$[g_{11}]$ & 6 & inner & $-1$ & the only orbit of $S_2(\p_{31}\p_7^2)^\new$ of dimension $6$\\
$[g_{12}]$ & 10 & inner & $+1$ & the only orbit of $S_2(\p_{31}\p_7^2)^\new$ of dimension $10$\\
$[h_1],[h_8]$ & 1 & each other & $-1$ & $a_{\p_{13}}=+6$, resp.\ $-6$\\
$[h_{12}],[h_{13}]$ & 3 & each other & $-1$ & dimension $3$, $\Tr(a_{\p_5})=+8$, resp.\ $-8$\\
$[h_{15}],[h_{16}]$ & 6 & each other & $+1$ & dimension $6$, $\Tr(a_{\p_5})=+16$, resp.\ $-16$\\
$[v_3],[v_5]$ & 2 & each other & $-1$ & dimension $2$, $\Tr(a_{\p_5})=+8$, resp.\ $-8$\\
$[v_{21}],[v_{22}]$ & 54 & each other & $-1$ & dimension $54$, $\Tr(a_{\p_5})=+44$, resp.\ $-44$\\
$[v_{23}],[v_{24}]$ & 56 & each other & $-1$ & dimension $56$, $\Tr(a_{\p_5})=+44$, resp.\ $-44$\\
$[v_{33}],[v_{34}]$ & 110 & each other & $+1$ & dimension $110$, $\Tr(a_{\p_5})=+64$, resp.\ $-64$\\
$[v_{35}],[v_{36}]$ & 118 & each other & $+1$ & dimension $118$, $\Tr(a_{\p_5})=+96$, resp.\ $-96$\\
\bottomrule
\end{tabular}

\subsection{\texorpdfstring{$F=\Q(\sqrt{61})$}{F=Q(sqrt 61)}, $\q=\p_{13}$, $t=7$}\label{app:Q61}
Here $\left(\frac{-1}{13}\right)=+1$, so twisting by $\psi_{\p_{13}}$ changes the sign of $W_\q$ on supercuspidal forms. The spaces have $11$, $19$, $22$ and $59$ orbits.

\smallskip\noindent\begin{tabular}{@{}lrlrl@{}}
\toprule
orbit & $\dim$ & twist & $W_\q$ & characterization\\
\midrule
$[f_{10}],[f_{11}]$ & 33 & each other & $+1$, $-1$ & dimension $33$, $\Tr(a_{\p_7})=-10$, resp.\ $+10$\\
$[g_{14}],[g_{17}]$ & 30 & each other & $-1$, $+1$ & candidate of dim.\ $30$, $\Tr(a_{\p_7})=+9$, resp.\ $-9$\\
$[g_{18}],[g_{19}]$ & 36 & each other & $-1$, $+1$ & dimension $36$, $\Tr(a_{\p_7})=-15$, resp.\ $+15$\\
$[h_{17}],[h_{20}]$ & 30 & each other & $+1$, $-1$ & candidate of dim.\ $30$, $\Tr(a_{\p_{11}})=+24$, resp.\ $-24$\\
$[h_{21}],[h_{22}]$ & 36 & each other & $+1$, $-1$ & dimension $36$, $\Tr(a_{\p_7})=+20$, resp.\ $-20$\\
$[v_{21}],[v_{30}]$ & 3 & each other & $-1$, $+1$ & $K_f=\Q(\zeta_7)^+$, $\Tr(a_{\p_7})=+6$, resp.\ $-6$\\
$[v_{22}],[v_{27}]$ & 3 & each other & $+1$, $-1$ & $K_f=\Q(\zeta_7)^+$, $\Tr(a_{\p_7})=+2$, resp.\ $-2$\\
$[v_{25}],[v_{26}]$ & 3 & each other & $+1$, $-1$ & $K_f=\Q(\zeta_7)^+$, $\Tr(a_{\p_7})=-10$, resp.\ $+10$\\
$[v_{48}],[v_{49}]$ & 18 & each other & $-1$, $+1$ & dimension $18$, $\Tr(a_{\p_7})=-36$, resp.\ $+36$\\
$[v_{54}],[v_{57}]$ & 33 & each other & $+1$, $-1$ & dimension $33$, $\Tr(a_{\p_7})=-38$, resp.\ $+38$\\
$[v_{55}],[v_{56}]$ & 33 & each other & $+1$, $-1$ & dimension $33$, $\Tr(a_{\p_7})=-34$, resp.\ $+34$\\
$[v_{58}],[v_{59}]$ & 39 & each other & $-1$, $+1$ & dimension $39$, $\Tr(a_{\p_7})=-50$, resp.\ $+50$\\
\bottomrule
\end{tabular}

\smallskip
\noindent Auxiliary orbit: $[f_1]$ is the orbit of dimension one of $S_2(\p_{13}^2)^\new$ with $\Tr(a_{\p_2})=+1$; it corresponds to the elliptic curve \texttt{169.2-a}.

\end{document}